\PassOptionsToPackage{monochrome}{xcolor}
\documentclass[10pt,a4paper]{article}

\usepackage[margin=1in]{geometry}
\usepackage{amsmath,amsthm,amsfonts,amssymb,amscd,mathrsfs}
\usepackage{empheq}
\usepackage{enumerate}
\usepackage{enumitem}
\usepackage{graphicx}
\usepackage{tikz}
\usepackage{subcaption}
\usepackage{booktabs}
\usepackage{array,tabularx}
\usepackage{bbm}
\usepackage{float}
\usepackage{algorithm}
\usepackage{algpseudocode}
\usepackage{etoolbox}
\usepackage{cite}
\usepackage{xcolor}
\usepackage[colorlinks=true,allcolors=black]{hyperref}
\usetikzlibrary{arrows.meta,decorations.pathmorphing}
\patchcmd{\abstract}{\small}{}{}{}

\newtheorem{theorem}{Theorem}[section]

\newtheorem{proposition}[theorem]{Proposition}
\newtheorem{lemma}[theorem]{Lemma}
\newtheorem{assumption}[theorem]{Assumption}
\newtheorem{problem}[theorem]{Problem}

\theoremstyle{remark}
\newtheorem{remark}[theorem]{Remark}

\newcommand{\R}{{\mathbb R}}

\newcommand{\nor}[1]{\left\lVert#1\right\rVert}

\newcommand{\norm}[1]{\nor{#1}}
\DeclareMathOperator{\diag}{diag}

\definecolor{deepblue}{RGB}{0,32,96}
\newcommand{\blue}[1]{\textcolor{blue}{#1}}

\newcommand{\IEEEPARstart}[2]{#1#2}
\newenvironment{IEEEkeywords}{\medskip\noindent\textbf{Keywords:} }{\par}
\newcommand{\STATE}{\State}
\newcommand{\FOR}{\For}
\newcommand{\ENDFOR}{\EndFor}

\allowdisplaybreaks[4]
\date{}

\begin{document}

\title{Optimal-Control-Enabled Hessian-Free Optimization%
	\setcounter{footnote}{-1}%
	\thanks{This  is an extended version of the two-column manuscript. This work is partially supported by NSFC grants 62173191 and 62673282. Corresponding author: Yuan-Hua Ni.}%
	\setcounter{footnote}{0}}

\author{Qingsheng Li%
	\thanks{\raggedright Qingsheng Li is with the College of Artificial Intelligence, Nankai University,
		Tianjin, China. Email:~{\tt 2120230488@mail.nankai.edu.cn}.}%
	~~~~ Yuan-Hua Ni%
	\thanks{\raggedright Yuan-Hua Ni is with the College of Artificial Intelligence, Nankai University,
		Tianjin, China. Email:~{\tt yhni@nankai.edu.cn}.} ~~~~ Huanshui Zhang\thanks{Huanshui Zhang is with the College of Electrical Engineering and Automation, Shandong University of Science and Technology, Qingdao 266590, China, and is also with the School of Control Science and Engineering, Shandong University, Jinan, Shandong 250061, China. Email: {\tt hszhang@sdu.edu.cn}.}
}

\maketitle

\begin{abstract}
This paper explores the Hessian-free optimization enabled by optimal control theory.   
For smooth strongly convex optimization, we develop a Hessian-free secant implementation of a predictor derived from finite-horizon optimal control, and the predictor combines several gradient predictions from the current local model into one search direction.
We replace the inverse of the shifted Hessian required by the predictor with a positive-definite matrix approximation, updated by inverse BFGS from successive displacements and regularized gradient differences.
The resulting method uses gradients and matrix-vector products, without Hessian evaluations or shifted linear solves.
A separate damping factor scales the final displacement; an adaptive choice tends to \(1\) as the gradient vanishes.
Under suitable local initialization of both the iterate and the matrix approximation, we prove local linear convergence for a fixed prediction horizon.
When the horizon grows without bound and the damping factors remain bounded away from zero and tend to \(1\), convergence is locally superlinear.
Numerical experiments compare computational performance with classical and reduced-curvature methods and examine the effect of adaptive damping.
A separate nonconvex example illustrates the effect of curvature shifting.
\end{abstract}

\begin{samepage}
\end{samepage}

\section{Introduction}
\IEEEPARstart{S}{mooth} strongly convex optimization is a basic class of problems in continuous optimization. Strong convexity ensures a unique minimizer, so the main challenge is not to avoid other local minima, but to approach this unique solution quickly and at a low computational cost \cite{boyd2004convex}. Optimization methods address this challenge through different trade-offs among per-iteration cost, curvature information, and convergence speed.
%
Gradient descent uses only the gradient at the current point and has modest computational and storage requirements. However, when curvature varies greatly across directions, the iterates may oscillate along steep directions while progressing slowly along flat ones \cite{polyak1964some}. Nesterov's accelerated methods use past iterates to build momentum and improve theoretical convergence rates for first-order methods under suitable conditions, although their practical performance depends on parameter choices \cite{nesterov1983method,nesterov2004introductory}. Newton's method uses the Hessian to describe local curvature and typically converges rapidly near a minimizer, but each iteration requires evaluating or approximating second-order information and solving a linear system. When the Hessian is singular or indefinite, additional safeguards are needed in computing and applying the direction, such as damping, line searches, or trust-region strategies \cite{bertsekas1999nonlinear,nocedal2006numerical,conn2000trust}.
%
Quasi-Newton methods seek a balance between first-order methods and Newton's method. BFGS, for example, learns curvature from displacements and gradient changes between successive iterates and preserves positive definiteness under suitable conditions \cite{dennis1977quasi,fletcher1970variable,goldfarb1970family,shanno1970conditioning,powell1971convergence}. Limited-memory BFGS retains only a small number of recent secant pairs, while Hessian-vector products and Hessian-free methods avoid explicitly forming the full Hessian \cite{liu1989limited,pearlmutter1994fast,martens2010deep}.

Prediction has several meanings in optimization. Momentum methods extrapolate from past iterates \cite{polyak1964some,nesterov1983method}; extragradient methods first construct an intermediate point and then evaluate the operator there \cite{korpelevich1976extragradient}; and Lookahead methods perform several inner optimization steps before using their result to update the outer variables \cite{zhang2019lookahead}. For time-varying objectives, prediction-correction methods estimate how the optimizer moves over time and then reduce the tracking error through correction steps \cite{simonetto2016prediction}. These methods use historical trends, additional trial points, or temporal changes in the objective. The prediction studied here has a different source: the objective is static, and future gradients are predicted by an auxiliary finite-horizon model rather than observed in advance. This model combines the predicted effects of the current update on subsequent gradients into a single search direction.
%
Control theory offers a natural way to describe such predictions. An optimization algorithm generates a trajectory: the iterates can be viewed as system states, and the update rule as a state evolution law. Stability, energy functions, and feedback analysis can then explain convergence and its dependence on parameters and disturbances \cite{wang2011control,su2016differential,wibisono2016variational,lessard2016analysis}. In distributed optimization, control methods coordinate multiple nodes that seek an optimum using local information and communication with their neighbors \cite{cortes2005coordination,cortes2006finite,gharesifard2014distributed,kia2015distributed}. Feedback optimization instead places a physical system in the optimization loop and adjusts its inputs using real-time measurements to accommodate model errors and changing operating conditions \cite{colombino2020online,hauswirth2021timescale,hauswirth2024robust}. These directions concern algorithm dynamics, node coordination, and physical system operation, respectively. Here, we use a control structure to design search directions for static optimization.

Finite-horizon optimal control accounts for both the current action and its effects over a future interval. The maximum principle uses costates to summarize how changes in the current state affect the total future cost \cite{pontryagin1962mathematical,bryson1975applied,bertsekas2017dynamic}, while model predictive control follows the principle of predicting several steps and applying only the first control input \cite{mayne2000constrained}.
Zhang et al. systematically applied this idea to static optimization: they formulated an auxiliary finite-horizon control problem with the candidate solution as the state and the optimization update as the control input, and used the costate equations to derive a search direction that incorporates gradients along the predicted trajectory \cite{zhang2024optimalcontrol}.
Their local explicit realization still requires a backward recursion along the prediction horizon. Subsequently, Wang et al. expanded the recursion of \cite{zhang2024optimalcontrol} with frozen local curvature into a finite matrix sum, obtained fixed- and growing-horizon predictors, and proved local superlinear convergence of the full-step growing-horizon method \cite{wang2025superlinear}.
The resulting direction uses the current gradient and curvature to approximate future gradient contributions, without evaluating gradients at future iterates.
These auxiliary control constructions, finite-sum directions, and convergence results form the basis of the present work.
%
This finite-sum representation connects the control formulation with familiar optimization directions.
The control weight \(M\), originally a penalty on displacement, appears as a Hessian shift when local curvature is frozen.
The horizon specifies how many model-based gradient corrections are included: a zero horizon gives a regularized Newton direction, while an increasing horizon makes the frozen-curvature direction approach the Newton direction \cite{wang2025superlinear}.
Curvature regularization and multistep correction therefore arise from the same auxiliary model.
The finite sum is also algebraically equivalent to a truncated preconditioned Richardson iteration for the Newton equation \cite{saad2003iterative}.
This connection explains how the horizon controls the accuracy of the direction, while the control construction identifies the shifted inverse that a Hessian-free implementation needs to approximate.

Two issues remain within this framework yet. First, the existing growing-horizon theory mainly concerns full steps. Because the prediction direction is based on a local model frozen at the current iterate, applying the full direction before reaching a neighborhood of the minimizer may produce large transient displacements. Second, although the fixed- and growing-horizon predictors avoid the backward recursion, evaluating their finite sum still requires the Hessian and applications of the shifted inverse \((M+H_k)^{-1}\). Wang et al. \cite{wang2025superlinear} reduced this cost using prescribed matrices or diagonal curvature approximations, but these simplifications do not learn the full curvature coupling between variables. These issues motivate adaptive damping of the prediction direction and a Hessian-free approximation of the required shifted inverse, with the aim of moderating transient displacements and reducing second-order computation while retaining fast local convergence.

{\clubpenalty=10000
Line searches select step lengths through function-value or directional-derivative tests \cite{armijo1966minimization,wolfe1969convergence,zhang2004nonmonotone}, whereas trust-region methods compare actual and predicted reduction \cite{conn2000trust}.
Barzilai-Borwein rules estimate a scalar curvature scale from recent secant data \cite{barzilai1988two}, while AdaGrad and Adam use accumulated gradient statistics for coordinatewise scaling \cite{duchi2011adaptive,kingma2015adam}.
The adaptive damping rule studied here uses the current gradient norm to scale the computed prediction direction, without trial-point function evaluations or changes to the predictor's curvature model.
For curvature approximation, diagonal models are inexpensive but omit off-diagonal coupling \cite{wang2025superlinear}.
Hessian-free truncated Newton and Newton-Krylov methods use Hessian-vector products in inner linear solves \cite{nash2000survey,pearlmutter1994fast,knoll2004jacobian}, whereas BFGS and limited-memory BFGS construct inverse-curvature approximations from displacements and gradient differences \cite{dennis1977quasi,liu1989limited}.
Our secant realization uses regularized gradient differences in inverse BFGS to approximate the shifted inverse required by the predictor, rather than the inverse Hessian targeted by standard BFGS.
It retains off-diagonal curvature information and evaluates the direction through matrix-vector operations, without Hessian evaluations, current Hessian-vector products, or shifted linear solves.

\par}

The main contributions are summarized as follows.

\begin{enumerate}
  \item We introduce the damping outside the finite-horizon costate prediction direction. Algorithm~1 uses fixed damping to scale the displacement generated by the fixed-horizon direction. Algorithm~2 adaptively scales the displacement according to the current gradient norm, reducing it when the gradient is large and asymptotically recovering the full step near the minimizer. This adjustment preserves the finite sum and the curvature model inside the predictor.

  Relative to the full-step predictors of Wang et al. \cite{wang2025superlinear}, this extension adjusts the displacement after the direction has been constructed. Classical line searches usually select a step length using function values or directional derivatives at trial points \cite{nocedal2006numerical,zhang2004nonmonotone}; the specific damping rule used here depends on the current gradient norm and the prescribed parameters, without additional function-value tests. The focus is on the local compatibility of this outer adjustment with the growing-horizon predictor. The matrix \(M\) continues to shift curvature within the direction, playing a different role from the damping factor.

  \item We propose Algorithm~3, a Hessian-free secant realization supporting both fixed and growing prediction horizons. It learns the shifted inverse \((M+H_k)^{-1}\) from regularized secant information and inserts the positive-definite surrogate into the horizon polynomial. The same update can thus retain curvature coupling between variables and support a locally superlinearly convergent growing-horizon configuration without Hessian evaluations or shifted linear solves.

  Standard inverse BFGS uses displacements and gradient changes to approximate \(H_k^{-1}\) \cite{nocedal2006numerical}, and some modified BFGS methods have already adjusted secant information to improve curvature approximations \cite{li2001modified}. We retain the inverse-BFGS update formula but use shifted secant data to approximate the inverse required by the predictor, then form a direction for the original objective through the finite-horizon polynomial. Compared with the diagonal-curvature predictor of Wang et al. \cite{wang2025superlinear}, Algorithm~3 maintains a full positive-definite inverse surrogate that can represent off-diagonal curvature coupling.

  \item We establish local convergence results for all three algorithms. Algorithm~1 converges locally linearly for every fixed \(\gamma\in(0,1]\), and Algorithm~2 retains its local superlinear rate under the stated damping compatibility condition. For Algorithm~3, horizon-uniform local estimates and directional consistency of the regularized secant update yield local superlinear convergence when the prediction horizon \(N_k \rightarrow \infty\) and the damping factor \(\gamma_k \rightarrow 1\), under suitable initialization and a positive lower bound on \(\gamma_k\).

  Wang et al. established superlinear convergence of the full-step predictor with exact local curvature \cite{wang2025superlinear}. Inexact Newton and quasi-Newton theories relate fast local convergence to direction accuracy \cite{dembo1982inexact,dennis1977quasi}. Here, the horizon tail, damping deviation, and shifted secant error are treated separately. In particular, the required directional accuracy is proved from the regularized inverse-BFGS update.

  \item The experiments compare fixed- and growing-horizon secant realizations with existing methods. A separate comparison isolates adaptive damping by keeping the growing-horizon direction formula, predictor parameters, and initial point unchanged. The experiments also illustrate curvature shifting at the tested negative-curvature point.

  Classical Richardson iteration and inexact Newton theory address iterative linear solves and approximation-error control, respectively \cite{saad2003iterative,dembo1982inexact}. Zhang et al. \cite{zhang2024optimalcontrol} formulated an auxiliary finite-horizon optimal control problem, and Wang et al. \cite{wang2025superlinear} derived the corresponding algebraic predictors. We use these connections to explain how the control weight and prediction horizon enter the direction approximation, and use targeted comparisons to distinguish the effects of the shifted secant approximation, outer damping, and curvature shifting. The negative-curvature experiment supports conclusions only for the tested example.
\end{enumerate}

The rest of the paper is organized as follows. Section~\ref{sec:preliminaries} sets out the optimization assumptions and reviews the finite-horizon control formulation. On this basis, the fixed-horizon, growing-horizon, and Hessian-free secant algorithms are introduced in Section~\ref{sec:algorithm-design}, followed by their local convergence analysis in Section~\ref{sec:convergence}. We then report numerical experiments in Section~\ref{sec:numerical-experiments} and conclude in Section~\ref{sec:conclusion}.

\emph{Notation.}
We use \(\norm{\cdot}\) for the Euclidean vector norm and its induced matrix norm, \(\norm{\cdot}_F\) for the Frobenius norm, and \(\rho(\cdot)\) for the spectral radius of a square matrix. The symbol \(I\) denotes the identity matrix of the required size. If \(A\) is square and \(r\) is a nonnegative integer, \(A^r\) is the \(r\)-th matrix power with \(A^0=I\). If \(S\) and \(T\) are symmetric matrices of the same size, \(S\succ0\) and \(S\succeq0\) mean that \(S\) is positive definite and positive semidefinite, respectively, and \(S\preceq T\) means that \(T-S\succeq0\).
%
Let \(f:\R^n\to\R\) denote the objective function. We write \(g(x):=\nabla f(x)\) and \(H(x):=\nabla^2 f(x)\) for its gradient and Hessian, respectively. At the iterate \(x_k\), we further use \(g_k:=g(x_k)\) and \(H_k:=H(x_k)\). The index \(k\) counts optimization iterations, while \(i\) labels a position along the auxiliary prediction horizon. The minimizer of \(f\) is denoted by \(x^\star\), and \(H_\star:=H(x^\star)\). The letters \(C,c,c_1,\ldots\) denote positive constants; their values may change from one place to another, but remain independent of the iteration index \(k\) in uniform bounds.
\section{Preliminaries}\label{sec:preliminaries}

This section provides the foundations for the proposed methods. We first state the optimization problem and its assumptions, then derive the basic curvature properties used in the subsequent analysis. We then introduce an auxiliary finite-horizon control structure. Its state, control and costate/adjoint equations reveal how future gradients enter the current update and lead to the practical predictors presented in the next section.

\subsection{Optimization Setting and Basic Properties}

We consider the unconstrained optimization problem
\begin{equation}
        \min_{x\in\R^n} f(x),
        \label{eq:problem}
\end{equation}
where \(x\) is the decision vector and \(f\) is the objective function. The following assumption specifies the smoothness and convexity properties of \(f\).

\begin{assumption}
\label{ass:main}
Function \(f:\R^n\to\R\) is twice continuously differentiable, \(\mu\)-strongly convex with \(\mu>0\), and has an \(L\)-Lipschitz continuous gradient. Moreover, the Hessian matrix \(H(x)=\nabla^2 f(x)\) is locally Lipschitz in a neighborhood of its minimizer.
\end{assumption}

The following lemma establishes the uniqueness of the minimizer and uniform bounds on the Hessian.

\begin{lemma}
\label{lem:hessian-bounds}
Under Assumption~\ref{ass:main}, \(f\) has a unique minimizer \(x^\star\),
and \(x^\star\) is the only point satisfying \(g(x)=\nabla f(x)=0\). Moreover,
\begin{equation}
        \mu I\preceq H(x)\preceq LI,\quad x\in\R^n .
        \label{eq:hessian-bounds}
\end{equation}
\end{lemma}

\begin{proof}
The existence of  minimizer follows from the coercivity. By the  \(\mu\)-strong convexity of $f$, for every \(x\in\R^n\), we have
\[
        f(x)\ge f(0)+g(0)^\top x+\frac{\mu}{2}\norm{x}^2 .
\]
The Cauchy-Schwarz inequality gives
$
        g(0)^\top x
        \ge
        -\norm{g(0)}\norm{x},
$
and therefore
\[
        f(x)
        \ge
        f(0)-\norm{g(0)}\,\norm{x}
        +\frac{\mu}{2}\norm{x}^2 .
\]
The right-hand side tends to \(+\infty\) as \(\norm{x}\to\infty\), and hence \(f\) is coercive. Since \(f\) is continuous, it attains its minimum on a compact sublevel set. Strong convexity implies strict convexity, so this minimizer is unique, denoted as \(x^\star\).

We next show that \(g(x)=0\) holds only at \(x^\star\). Since the problem is unconstrained and \(f\) is differentiable, the first-order necessary condition at \(x^\star\) yields
\(
        g(x^\star)=0 .
\)
Conversely, let \(\bar x\in\R^n\) satisfy \(g(\bar x)=0\). The strong-convexity inequality gives, for every \(y\in\R^n\),
\[
        \begin{aligned}
        f(y)&\ge f(\bar x)+g(\bar x)^\top(y-\bar x)+\frac{\mu}{2}\norm{y-\bar x}^2\\
        &=f(\bar x)+\frac{\mu}{2}\norm{y-\bar x}^2 .
        \end{aligned}
\]
Thus, \(f(y)\ge f(\bar x)\) for all \(y\in\mathbb{R}^n\), which implies that
\(\bar x\) is a global minimizer. By the uniqueness of minimizer, \(\bar x=x^\star\). Therefore, \(g(x)=0\) if and only if \(x=x^\star\).

We finally establish the Hessian bounds. Fix arbitrary \(x\in\R^n\) and \(v\in\R^n\), and define
\[
        \phi(t):=f(x+tv),\quad t\in\R .
\]
Since \(f\) is twice continuously differentiable, it holds
\[
        \phi''(0)=v^\top H(x)v .
\]
Applying the \(\mu\)-strong convexity inequality of \(f\) to \(x+tv\) and \(x+sv\) gives, for all \(s,t\in\R\),
\[
        \phi(s)
        \ge
        \phi(t)+\phi'(t)(s-t)
        +\frac{\mu}{2}(s-t)^2\norm{v}^2 .
\]
Thus, \(\phi\) is \(\mu\norm{v}^2\)-strongly convex. Equivalently, the scalar function \(t\mapsto \phi(t)-\frac{\mu}{2}t^2\norm{v}^2\) is convex. Its second derivative at \(0\) is therefore nonnegative, which gives
\[
        v^\top H(x)v-\mu\norm{v}^2\ge0 .
\]
Hence, \(v^\top H(x)v\ge \mu\norm{v}^2\). Since \(v\) is arbitrary, we have
\[
        H(x)\succeq \mu I .
\]
For the upper bound, use the \(L\)-Lipschitz continuity of \(g\). For \(t\ne0\),
\[
        \norm{g(x+tv)-g(x)}
        \le
        L|t|\,\norm{v}.
\]
Dividing both sides of this inequality by \(|t|\) and letting \(t\to0\) yields
\[
        \norm{H(x)v}\le L\norm{v}.
\]
Consequently, the Cauchy-Schwarz inequality gives
\[
        v^\top H(x)v
        \le
        \norm{v}\,\norm{H(x)v}
        \le
        L\norm{v}^2 .
\]
Thus, \(H(x)\preceq LI\). Combining the lower and upper estimates gives
\[
        \mu\norm{v}^2
        \le
        v^\top H(x)v
        \le
        L\norm{v}^2 ,
        \quad \forall v\in\R^n .
\]
This quadratic-form inequality is equivalent to \eqref{eq:hessian-bounds}.
\end{proof}
\begin{remark}
		Lemma~\ref{lem:hessian-bounds} has two direct consequences. First, \(M+H(x)\) is uniformly positive definite for every \(M\succ0\), so \((M+H(x))^{-1}\) is well defined.
	Second, let \(s_k=x_{k+1}-x_k\) and \(y_k=g(x_{k+1})-g(x_k)\). Strong convexity gives \(s_k^\top y_k\ge\mu\norm{s_k}^2\). Together with \(M\succ0\), this yields
	\[
	\begin{aligned}
	s_k^\top(Ms_k+y_k)&=s_k^\top M s_k+s_k^\top y_k\\
	&\ge\bigl(\lambda_{\min}(M)+\mu\bigr)\norm{s_k}^2>0
	\end{aligned}
	\]
	with $s_k\ne0$. We will use the bounds
	\[
	M+\mu I
	\preceq
	M+H(x)
	\preceq
	M+LI,
	\]
	which is later used to choose the initial inverse surrogate \(P_0\) for the secant costate predictor.
\end{remark}

\subsection{Finite-Horizon Control Structure}

Following the finite-horizon control construction of Zhang et al. \cite{zhang2024optimalcontrol}, we associate the current iterate \(x_k\) with the following auxiliary control problem. Fix a horizon \(N\ge0\) and a symmetric matrix \(M\succ0\). Let the state \(X_i\in\R^n\) and control \(u_i\in\R^n\) satisfy
\begin{equation}
        X_{i+1}=X_i+u_i,\quad X_0=x_k,\quad i=0,\ldots,N.
        \label{eq:control-dynamics}
\end{equation}
The associated finite-horizon cost is
\begin{equation}
        J_N(x_k;u)
        =
        \sum_{i=0}^{N}
        \left(
        f(X_i)+\frac12 u_i^\top M u_i
        \right)
        +f(X_{N+1})
        \label{eq:control-objective}
\end{equation}
with \(u=(u_0,\ldots,u_N)\). This auxiliary problem is introduced to generate the control input and
the associated costates, which encode the predicted future gradients; the
optimization objective remains the minimization of \(f\).
Under Assumption~\ref{ass:main}, the dynamics give
\[
        X_i=x_k+\sum_{\ell=0}^{i-1}u_\ell,
        \quad i=1,\ldots,N+1,
\]
thus every \(X_i\) is affine in the stacked control vector \(u\), and every state cost \(f(X_i)\) is convex in \(u\). Since \(f(x)\ge f(x^\star)\) and \(M\succ0\), we have
\[
        J_N(x_k;u)
        \ge
        (N+2)f(x^\star)
        +\frac{\lambda_{\min}(M)}{2}
        \sum_{i=0}^{N}\norm{u_i}^2 .
\]
Viewing the finite control sequence \(u=(u_0,\ldots,u_N)\) as a stacked vector in \(\R^{(N+1)n}\), \(J_N(x_k;u)\) is continuous and coercive, and therefore attains a minimum. The objective \(J_N(x_k;u)\) is the sum of a \(\lambda_{\min}(M)\)-strongly convex quadratic control penalty and convex state costs. It is therefore strongly convex in \(u\), which ensures that the minimizing control is unique. The state dynamics then uniquely determine the corresponding state trajectory.

The discrete-time Hamiltonian associated with \eqref{eq:control-dynamics}--\eqref{eq:control-objective} is
\begin{equation}
        \mathcal H_i(X_i,u_i,p_{i+1})
        =
        f(X_i)+\frac12 u_i^\top M u_i
        +p_{i+1}^\top(X_i+u_i),
        \label{eq:hamiltonian}
\end{equation}
which combines the current stage cost with the state transition. In particular, \(p_{i+1}^\top(X_i+u_i)\) accounts for the effect of \(X_i\) and \(u_i\) on the next state, where the costate/adjoint variable \(p_{i+1}\) represents the sensitivity of the remaining cost to that state.
%
The discrete-time maximum principle \cite{bertsekas2017dynamic,yong1999stochastic} requires an optimal trajectory to satisfy \(p_i=\nabla_{X_i}\mathcal H_i\), \(0=\nabla_{u_i}\mathcal H_i\), and the terminal condition \(p_{N+1}=g(X_{N+1})\). Evaluating these derivatives in \eqref{eq:hamiltonian} gives
\begin{empheq}[left=\empheqlbrace]{align}
        \, &p_i=g(X_i)+p_{i+1},
        \label{eq:costate-recursion}\\
      \, & p_{N+1}=g(X_{N+1}),
        \label{eq:terminal-costate}\\
     \,   & Mu_i+p_{i+1}=0,
        \quad i=0,\ldots,N.
        \label{eq:stationarity}
\end{empheq}
As shown above, the reduced problem in the stacked control vector \(u\) is finite dimensional and strongly convex, and thus, the first-order conditions characterize its unique optimum.
%
The stationarity condition \eqref{eq:stationarity} gives \(u_i=-M^{-1}p_{i+1}\).
Substituting this expression into the state equation yields
\begin{equation}
        X_{i+1}=X_i-M^{-1}p_{i+1}.
        \label{eq:state-costate-update}
\end{equation}
Starting from the terminal condition \eqref{eq:terminal-costate} and applying \eqref{eq:costate-recursion} backward give
\begin{equation}
        p_{i+1}
        =
        \sum_{j=i+1}^{N+1} g(X_j),
        \quad i=0,\ldots,N.
        \label{eq:future-gradient-sum}
\end{equation}
Thus, \(p_{i+1}\) accumulates the gradients from stages \(i+1\) to \(N+1\).
In particular, \(u_0=-M^{-1}p_1\). Using this control input as an optimization step suggests
\begin{equation}
        x_{k+1}^{\rm exact}=x_k+u_0
        =
        x_k-M^{-1}p_1
        =
        x_k-M^{-1}\sum_{j=1}^{N+1}g(X_j).
        \label{eq:exact-control-update}
\end{equation}
This update is only formal because the state \(X_j\) comes from the coupled forward-backward system \eqref{eq:costate-recursion}--\eqref{eq:state-costate-update}. Computing them would require solving a new finite-horizon control problem at
each outer iteration. We therefore use \eqref{eq:exact-control-update} only to identify the future-gradient quantity that our practical predictors will approximate.

For \(N=0\), \eqref{eq:exact-control-update} reduces to
\[
        M(x_k-x_{k+1})=g(x_{k+1}),
\]
which is the proximal point step for the gradient operator \cite{rockafellar1976monotone}. Thus, the shortest horizon recovers a classical implicit method. We focus on \(N>0\) below, where the costate predicts several future gradients.

\section{Algorithm Design}\label{sec:algorithm-design}

This section presents three costate prediction algorithms within the finite-horizon control framework. Algorithms~1 and 2 are the damped reference realizations based on the control construction of Zhang et al. \cite{zhang2024optimalcontrol} and the algebraic predictors of Wang et al. \cite{wang2025superlinear}, whereas Algorithm~3 is our Hessian-free secant extension. Algorithm~1 uses a fixed horizon and fixed outer damping. Algorithms~2 and 3 permit adaptive damping, and Algorithm~3 supports both fixed and growing horizons with the same secant update. In every case, the direction is constructed first and then scaled in the outer update.

\subsection{Algorithm 1: Damped Fixed-Horizon Costate Prediction Algorithm.}
Zhang et al. \cite{zhang2024optimalcontrol} derived the finite-horizon state-costate relation and a local backward approximation of its search direction. Wang et al. \cite{wang2025superlinear} subsequently expanded the backward recursion with frozen local curvature into the finite matrix sum used below and expressed the resulting direction as the Newton direction minus a horizon-dependent remainder. Algorithm~1 adopts this fixed-horizon direction without changing it and differs by applying the explicit outer factor \(\gamma\). This factor moderates the displacement produced by the frozen local model, while \(\gamma=1\) exactly recovers the full-step reference method. The analysis in Section~\ref{sec:convergence} shows that the resulting fixed-horizon map locally contracts the distance to \(x^\star\) in a suitable weighted norm for every \(\gamma\in(0,1]\). We therefore use Algorithm~1 as a damped reference method and as the ideal map for Algorithm~3, rather than claim a new fixed-horizon direction.

Equation \eqref{eq:future-gradient-sum} shows that the first step should use model-predicted future gradients. For completeness, we summarize how the exact state-costate identity leads to the fixed-horizon reference direction \cite{zhang2024optimalcontrol,wang2025superlinear}.
%
Starting from the exact coupled state-costate system
\eqref{eq:costate-recursion}--\eqref{eq:state-costate-update}, we define the state decrement
\[
        d_i:=X_i-X_{i+1}=M^{-1}p_{i+1},
        \quad i=0,\ldots,N.
\]
For notational convenience, set \(p_{N+2}=0\) and \(d_{N+1}=0\). Shifting the costate recursion by one index gives
\[
        p_{i+1}=g(X_{i+1})+p_{i+2},
        \quad i=0,\ldots,N,
\]
where the terminal case \(i=N\) is included through \(p_{N+2}=0\). Substituting \(p_{i+1}=Md_i\), \(p_{i+2}=Md_{i+1}\), and \(X_{i+1}=X_i-d_i\) yields the implicit nonlinear relation
\begin{equation}
        Md_i= g(X_i-d_i)+Md_{i+1},
        \quad d_{N+1}=0 .
        \label{eq:implicit-local}
\end{equation}
Thus, future information enters the current decrement \(d_i\) through the gradient at the next predicted state and the next costate. This backward dependence also makes the exact relation expensive: \eqref{eq:implicit-local} is a nonlinear backward system coupled with the forward state recursion.

To describe the local backward approximation of Zhang et al. \cite{zhang2024optimalcontrol}, we linearize the gradient term \(g(X_i-d_i)\) in \eqref{eq:implicit-local} about the predicted state \(X_i\).
The locality needed for the Taylor expansions follows from Assumption~\ref{ass:main}. Let \(e=x_k-x^\star\), and denote the optimal control cost by \(J_N^\star(x_k)\). The feasible controls \(u_0=-e\) and \(u_i=0\) for \(i=1,\ldots,N\) place every state after \(X_0\) at \(x^\star\). Comparing this cost with the optimum and using strong convexity and Lipschitz continuity of the gradient give, for the optimal predicted states,
\[
\begin{aligned}
 \frac{\mu}{2}\sum_{i=0}^{N+1}\norm{X_i-x^\star}^2
 &\le J_N^\star(x_k)-(N+2)f(x^\star)\\
 &\le f(x_k)-f(x^\star)+\frac12 e^\top Me\\
 &\le \frac{L+\lambda_{\max}(M)}{2}\norm{e}^2.
\end{aligned}
\]
Consequently,
\[
 \begin{gathered}
 \max_{0\le i\le N+1}\norm{X_i-x^\star}
 \le C_M\norm{x_k-x^\star},\\
 C_M:=\sqrt{\frac{L+\lambda_{\max}(M)}{\mu}},
 \end{gathered}
\]
where \(C_M\) is independent of \(N\). \blue{Thus, for \(x_k\) sufficiently close to \(x^\star\), all optimal predicted states lie in a fixed convex neighborhood of \(x^\star\) on which \(H\) is Lipschitz continuous. By convexity, the line segment between each pair of consecutive states \(X_i\) and \(X_{i+1}\) lies in the same neighborhood. The feasible control sequence \(u_0=-e\), \(u_i=0\) for \(i=1,\ldots,N\), is used only to bound \(J_N^\star(x_k)\), not to compute the search direction.}
At \(i=N\), \(d_{N+1}=0\), hence \eqref{eq:implicit-local} gives
\[
        Md_N=g(X_N-d_N).
\]
Expanding \(g(X_N-d_N)\) at \(X_N\) gives
\[
        g(X_N-d_N)
        =
        g(X_N)-H(X_N)d_N+O(\norm{d_N}^2).
\]
Neglecting the quadratic remainder leads to 
\[
        Md_N\approx g(X_N)-H(X_N)d_N,
\]
and therefore
\begin{equation}
        d_N\approx (M+H(X_N))^{-1}g(X_N).
        \label{eq:terminal-taylor}
\end{equation}
For \(i=N-1,\ldots,0\), the same expansion in \eqref{eq:implicit-local} gives
\[
        g(X_i-d_i)
        =
        g(X_i)-H(X_i)d_i+O(\norm{d_i}^2).
\]
Neglecting the higher-order term yields
\[
        Md_i\approx g(X_i)-H(X_i)d_i+Md_{i+1},
\]
and thus
\begin{equation}
        d_i\approx
        (M+H(X_i))^{-1}
        \bigl(g(X_i)+Md_{i+1}\bigr).
        \label{eq:taylor-backward}
\end{equation}
Equations \eqref{eq:terminal-taylor}-\eqref{eq:taylor-backward} provide a local approximation, but they are still not an explicit algorithm. The predicted state \(X_i\) is unknown, and the matrix \(M+H(X_i)\) changes with \(i\). To compute the direction \(d_0\), one must start from the terminal value \(d_{N+1}=0\) and evaluate \(d_N,d_{N-1},\ldots,d_0\) in reverse order. Since the predicted trajectory changes when \(x_k\) is updated, this entire backward sweep must be repeated at each outer iteration.

\begin{algorithm}[t]
	\color{black}
	\caption{Damped Fixed-Horizon Costate Prediction Algorithm}
	\label{alg:fixed}
	\begin{algorithmic}[1]
		\STATE \textbf{Input:} \(x_0\), horizon \(N\), weight \(M\succ0\), damping \(\gamma\in(0,1]\).
		\FOR{\(k=0,1,2,\ldots\)}
		\STATE Compute \(g_k=\nabla f(x_k)\), \(H_k=\nabla^2 f(x_k)\).
		\STATE Form \(A_k=(M+H_k)^{-1}M\), \(B_k=(M+H_k)^{-1}\).
		\STATE Compute \(d_k=\sum_{r=0}^{N}A_k^rB_kg_k\).
		\STATE Update \(x_{k+1}=x_k-\gamma d_k\).
		\ENDFOR
	\end{algorithmic}
\end{algorithm}

To obtain a computable recursion whose coefficients do not vary along the prediction horizon, we evaluate the gradient and Hessian at the current iterate \(x_k\) and keep them fixed at all prediction stages. This avoids reconstructing the full predicted trajectory and uses only the derivative information available at the beginning of the outer iteration.
Specifically, we replace \((g(X_i),H(X_i))\) by
\[
        g(X_i)\approx g(x_k)=g_k,
        \quad
        H(X_i)\approx H(x_k)=H_k .
\]
This is a coefficient-freezing approximation, not a Taylor expansion that retains \(X_i-x_k\). Applying this approximation to the local costate relations yields a computable predictor that depends only on \(g_k\) and \(H_k\). For compact notation, define
\[
        B_k=(M+H_k)^{-1},\quad A_k=B_kM .
\]
Under this frozen model, \eqref{eq:terminal-taylor}-\eqref{eq:taylor-backward} becomes the constant-coefficient backward recursion
\begin{equation}
        \bar d_N=B_kg_k,\quad
        \bar d_i=B_kg_k+A_k\bar d_{i+1},
        \quad i=N-1,\ldots,0.
        \label{eq:frozen-backward}
\end{equation}
Here, \(\bar d_i\) approximates \(d_i\) under the frozen model. Because \(A_k\) and \(B_k\) do not depend on \(i\), the recursion can be expanded exactly:
\[
        \bar d_N=B_kg_k,\quad
        \bar d_{N-1}=B_kg_k+A_kB_kg_k,
\]
and one more step gives
\[
        \bar d_{N-2}
        =
        B_kg_k+A_kB_kg_k+A_k^2B_kg_k.
\]
Continuing by induction yields
\[
        \bar d_i
        =
        \sum_{r=0}^{N-i}A_k^rB_kg_k,
        \quad i=0,\ldots,N.
\]
Taking \(i=0\) gives
\begin{equation}
        \bar d_0
        =
        \sum_{r=0}^{N}A_k^rB_kg_k.
        \label{eq:finite-sum}
\end{equation}
Thus, the finite sum gives exactly the same direction as the frozen backward recursion, without explicitly carrying out the backward recursion along the prediction horizon. We therefore use the finite-sum quantity \(\bar d_0\) as the fixed-horizon search direction in Algorithm~\ref{alg:fixed}.

Under Assumption~\ref{ass:main}, strong convexity gives \(H_k\succeq\mu I\succ0\), so \(H_k\) is invertible. This property allows us to rewrite the finite sum in a form that makes its relation to the Newton direction explicit and is also convenient for convergence analysis. Indeed, as
\[
        I-A_k
        =
        I-B_kM
        =
        B_k(M+H_k)-B_kM
        =
        B_kH_k,
\]
we have \(B_k=(I-A_k)H_k^{-1}\). Substituting this identity into \eqref{eq:finite-sum} gives the telescoping series
\[
        \sum_{r=0}^{N}A_k^rB_k
        =
        \sum_{r=0}^{N}A_k^r(I-A_k)H_k^{-1}
        =
        (I-A_k^{N+1})H_k^{-1},
\]
which implies
\begin{equation}
        \bar d_0
        =
        (I-A_k^{N+1})H_k^{-1}g_k.
        \label{eq:closed-form}
\end{equation}
Equation \eqref{eq:closed-form} separates \(\bar d_0\) into the Newton direction \(H_k^{-1}g_k\) and the horizon-dependent remainder \(A_k^{N+1}H_k^{-1}g_k\). When \(N=0\), this expression reduces to the regularized direction \((M+H_k)^{-1}g_k\). As \(N\) increases, only the remainder changes. If \(\rho(A_k)<1\), then \(A_k^{N+1}\) converges to zero, and \(\bar d_0\) approaches the Newton direction. The convergence analysis below establishes this spectral condition near the minimizer. The closed form \eqref{eq:closed-form} is used only for interpretation and analysis; the algorithm evaluates the equivalent finite sum \eqref{eq:finite-sum} without explicitly computing \(H_k^{-1}\).

Algorithm~\ref{alg:fixed} summarizes the fixed-horizon method. At each iteration, it computes \(g_k\), \(H_k\), \(A_k\), and \(B_k\), evaluates the finite sum, and takes a damped step. Because the horizon enters only through the powers of \(A_k\), this computation requires no backward recursion.
To improve the relative accuracy of the finite-sum approximation to the Newton direction, Algorithm~2 increases the prediction horizon with the iteration index.

\subsection{{Algorithm 2: Adaptively Damped Growing-Horizon Costate Prediction Algorithm.}}
The growing-horizon choice \(N_k=k\), its finite-sum direction, and the full-step superlinear result follow Wang et al. \cite{wang2025superlinear}. Algorithm~2 retains this direction and allows the outer damping factor to depend on the current gradient. Writing the adaptive damping factor as \(\gamma_k=\Gamma(\norm{g_k})\), the choice \(\Gamma(s)\equiv1\) recovers the method of Wang et al. \cite{wang2025superlinear}, while a fixed damping factor \(\Gamma(s)\equiv\gamma<1\) gives a conservative linearly convergent realization. As a simple admissible adaptive damping rule, we consider
\[
        \Gamma(s)=\frac{1}{1+\tau s/\sqrt n},
        \quad \tau\ge0.
\]
This factor reduces the displacement when the gradient is large and approaches the full step near the minimizer. Because \(1-\gamma_k\le \tau\norm{g_k}/\sqrt n\), its damping contribution is locally of second order. The analysis in Section~\ref{sec:convergence} therefore extends the full-step superlinear result to this adaptively damped realization.

\begin{algorithm}[t]
	\color{black}
	\caption{Adaptively Damped Growing-Horizon Costate Prediction Algorithm}
	\label{alg:growing}
	\begin{algorithmic}[1]
		\STATE \textbf{Input:} \(x_0\), weight \(M\succ0\), adaptive damping rule \(\Gamma:[0,\infty)\to(0,1]\).
		\FOR{\(k=0,1,2,\ldots\)}
		\STATE Compute \(g_k=\nabla f(x_k)\), \(H_k=\nabla^2 f(x_k)\).
		\STATE Form \(A_k=(M+H_k)^{-1}M\), \(B_k=(M+H_k)^{-1}\).
		\STATE Compute \(\widehat d_k=\sum_{r=0}^{k}A_k^rB_kg_k\).
		\STATE Set the adaptive damping factor \(\gamma_k=\Gamma(\norm{g_k})\) and update \(x_{k+1}=x_k-\gamma_k\widehat d_k\).
		\ENDFOR
	\end{algorithmic}
\end{algorithm}

At iteration \(k\), we therefore define the growing-horizon direction by
\begin{equation}
        \widehat d_k
        =
        \sum_{r=0}^{k}A_k^rB_kg_k.
        \label{eq:growing-sum}
\end{equation}
In the strongly convex setting, its equivalent closed form is
\begin{equation}
        \widehat d_k
        =
        (I-A_k^{k+1})H_k^{-1}g_k.
        \label{eq:growing-closed}
\end{equation}
\blue{Equation \eqref{eq:growing-closed} expresses the growing-horizon direction \(\widehat d_k\) as the Newton direction \(H_k^{-1}g_k\) minus the term \(A_k^{k+1}H_k^{-1}g_k\).
This term is the truncation error of the finite-sum approximation to the Newton direction.
Under the uniform local stability bound established in Section~\ref{sec:convergence}, \(\norm{A_k^{k+1}}\to0\) as \(k\to\infty\).
Consequently, \(\widehat d_k\) approximates the Newton direction with vanishing relative error.} This mechanism underlies the superlinear convergence proved later. In implementation, however, the method evaluates the finite sum \eqref{eq:growing-sum}; the closed form \eqref{eq:growing-closed} is used only for analysis, and \(H_k^{-1}\) is never formed. Algorithm~\ref{alg:growing} implements this construction by setting the horizon equal to the iteration index \(k\). Early iterations use short predictions, while later iterations include more terms, without requiring a restart rule or a boundary-value solve.

\subsection{Algorithm 3: Damped Hessian-Free Secant Costate Prediction Algorithm.}

Algorithms~1 and 2 require Hessian evaluations and linear solves with \(M+H_k\). Wang et al. also considered lower-cost prescribed-matrix and reduced-curvature variants \cite{wang2025superlinear}. Algorithm~3 instead learns a positive-definite approximation of the full shifted inverse \((M+H_k)^{-1}\) from regularized secant pairs. Its outer factor \(\gamma_k\) scales the displacement without changing this target. We allow a finite horizon \(N_k\) at every iteration: a fixed choice recovers the fixed-horizon realization, while a growing choice enables a superlinearly convergent configuration under the local conditions established in Section~\ref{sec:convergence}.

Let \(P_k\succ0\) approximate \((M+H_k)^{-1}\). With horizon \(N_k\ge0\), define
\begin{equation}
        d_k^{\rm sec}
        =
        \sum_{r=0}^{N_k}(P_kM)^rP_kg_k,
        \label{eq:secant-direction}
\end{equation}
and the update is \(x_{k+1}=x_k-\gamma_kd_k^{\rm sec}\). Fixed \(N_k=N\) and \(\gamma_k=\gamma\) give the fixed-horizon configuration. For the growing-horizon configuration, a simple choice is
\begin{equation}\label{eq:secant-adaptive-damping}
 N_k=k,\quad \gamma_k=\frac{1}{1+\tau\norm{g_k}/\sqrt n},\quad \tau\ge0.
\end{equation}
The matrix \(M\) remains fixed in both cases.
To update \(P_k\) after taking the step, define the regularized secant pair
\begin{equation}
        s_k=x_{k+1}-x_k,\quad
        y_k=g_{k+1}-g_k,\quad
        t_k=Ms_k+y_k .
        \label{eq:regularized-secant-pair}
\end{equation}
When the segment joining \(x_k\) and \(x_{k+1}\) lies in a fixed neighborhood of \(x^\star\) on which \(H\) is Lipschitz continuous, \(y_k=H_k s_k+O(\norm{s_k}^2)\), and hence \(t_k=(M+H_k)s_k+O(\norm{s_k}^2)\). This relation leads to the regularized secant condition
\begin{equation}
        P_{k+1}t_k=s_k.
        \label{eq:regularized-secant-condition}
\end{equation}

\begin{algorithm}[t]
	\color{black}
	\caption{Damped Hessian-Free Secant Costate Prediction Algorithm}
	\label{alg:secant}
	\begin{algorithmic}[1]
		\STATE {\textbf{Input:} \(x_0\), horizon schedule \(\{N_k\}\), fixed \(M\succ0\), damping rule \(\Gamma\), \(P_0\succ0\).}
		\STATE Compute \(g_0=\nabla f(x_0)\).
		\FOR{\(k=0,1,2,\ldots\)}
		\STATE {\textbf{If} \(\norm{g_k}=0\), terminate and return \(x_k\).}
		\STATE Set \(q=P_kg_k\) and \(d=q\).
		\STATE {Choose \(N_k\ge0\) and set \(\gamma_k=\Gamma(\norm{g_k})\in(0,1]\).}
		\FOR{{\(r=1,\ldots,N_k\)}}
		\STATE \(q=P_kMq\), \(d=d+q\).
		\ENDFOR
		\STATE {Update \(x_{k+1}=x_k-\gamma_k d\).}
		\STATE Compute \(g_{k+1}=\nabla f(x_{k+1})\).
		\STATE Set \(s_k=x_{k+1}-x_k\), \(y_k=g_{k+1}-g_k\), \(t_k=Ms_k+y_k\).
		\STATE Update \(P_{k+1}\) by \eqref{eq:regularized-bfgs}.
		\STATE Set \(g_k\leftarrow g_{k+1}\).
		\ENDFOR
	\end{algorithmic}
\end{algorithm}

The secant condition alone does not uniquely determine \(P_{k+1}\), so we use the inverse BFGS update. It is symmetric and preserves positive definiteness provided \(s_k^\top t_k>0\), ensuring that \(P_k\) remains a valid inverse-curvature surrogate. Strong convexity guarantees this curvature condition because
\[
        \begin{aligned}
        s_k^\top t_k&=s_k^\top Ms_k+s_k^\top y_k\\
        &=s_k^\top Ms_k\\
        &\quad+\int_0^1 s_k^\top H(x_k+\tau s_k)s_k\,d\tau>0.
        \end{aligned}
\]
The strict inequality follows from \(M\succ0\) and \(H(x)\succeq\mu I\) along the segment between \(x_k\) and \(x_{k+1}\). The inverse BFGS update can therefore be applied to the regularized pair \((s_k,t_k)\):
\begin{equation}
        \begin{aligned}
        P_{k+1}&=(I-\rho_k s_kt_k^\top)P_k(I-\rho_k t_ks_k^\top)\\
        &\quad+\rho_k s_ks_k^\top,
        \quad \rho_k=\frac{1}{t_k^\top s_k}.
        \end{aligned}
        \label{eq:regularized-bfgs}
\end{equation}
\blue{The relationship between Algorithm~\ref{alg:secant} and standard inverse BFGS is discussed in Section~\ref{sec:classical-methods}.}

\subsection{\texorpdfstring{\blue{Relation to Classical Optimization Methods}}{Relation to Classical Optimization Methods}}
\label{sec:classical-methods}

{\color{blue}
The finite-sum direction \eqref{eq:finite-sum} is used by Algorithm~\ref{alg:fixed} with a fixed horizon and by Algorithm~\ref{alg:growing} with \(N=k\). Fix \(x_k\) and \(N\), and denote the exact Newton direction by \(d_k^{\mathrm{Newt}}=H_k^{-1}g_k\). Starting from \(z^{(0)}=0\), consider the stationary preconditioned Richardson iteration
\[
        z^{(r+1)}
        =z^{(r)}+B_k\bigl(g_k-H_kz^{(r)}\bigr),
        \quad B_k=(M+H_k)^{-1}.
\]
Since \(I-B_kH_k=B_kM=A_k\), the direction error \(e^{(r)}:=d_k^{\mathrm{Newt}}-z^{(r)}\) satisfies
\[
        e^{(r+1)}=A_ke^{(r)},
        \quad
        e^{(N+1)}=A_k^{N+1}H_k^{-1}g_k.
\]
Consequently,
\[
        z^{(N+1)}
        =\sum_{r=0}^{N}A_k^rB_kg_k
        =(I-A_k^{N+1})H_k^{-1}g_k
        =\bar d_0.
\]
This identity shows that a horizon of length \(N\) produces exactly \(N+1\) Richardson corrections, or equivalently a degree-\(N\) polynomial in \(A_k=I-B_kH_k\). Moreover, \(A_k=(M+H_k)^{-1}M\) is similar to a symmetric matrix because
\[
        \begin{aligned}
        &(M+H_k)^{1/2}A_k(M+H_k)^{-1/2}\\
        &\quad=(M+H_k)^{-1/2}M(M+H_k)^{-1/2}.
        \end{aligned}
\]
Because \(0\prec M\prec M+H_k\), all its eigenvalues lie in \((0,1)\). Hence \(\rho(A_k)<1\), \blue{the matrix powers \(A_k^r\) tend to zero as \(r\to\infty\)}, and the infinite series \(\sum_{r=0}^{\infty}A_k^rB_k\) equals \(H_k^{-1}\). The finite-horizon direction is therefore a truncated polynomial approximation to the Newton direction, and the term \(A_k^{N+1}H_k^{-1}g_k\) is exactly its directional truncation error \cite{saad2003iterative}.

\blue{For a fixed iterate \(x_k\), the finite-sum direction \(\bar d_0\) in \eqref{eq:finite-sum} is exactly the result of \(N+1\) preconditioned Richardson corrections to \(H_kd=g_k\), starting from zero.
The control penalty \(M\) specifies the shift in \(B_k=(M+H_k)^{-1}\), while the horizon \(N\) fixes the number of corrections.
Algorithm~1 prescribes this horizon instead of using a residual stopping test and applies the resulting vector in one damped outer update.
For \(N=0\), the direction is \(B_kg_k\); as \(N\to\infty\), it approaches \(H_k^{-1}g_k\) because \(\rho(A_k)<1\).
All corrections use the same \(g_k\), \(H_k\), and \(B_k\): increasing the horizon adds matrix-vector operations, not derivative evaluations at predicted future states.
The local model is updated at the next outer iterate.}

\blue{The identity \(\bar d_0=(I-A_k^{N+1})H_k^{-1}g_k\) in \eqref{eq:closed-form} gives the Newton residual of the finite-sum direction \(\bar d_0\).
For \(g_k\ne0\), the residual in \(H_kd=g_k\) and the relative residual (forcing ratio) satisfy}
\[
        \begin{gathered}
        g_k-H_k\bar d_0
        =H_kA_k^{N+1}H_k^{-1}g_k,\\
        \frac{\norm{g_k-H_k\bar d_0}}{\norm{g_k}}
        \le \norm{H_kA_k^{N+1}H_k^{-1}}.
        \end{gathered}
\]
\blue{For a fixed horizon \(N\), the forcing ratio generally does not tend to zero as \(x_k\to x^\star\), consistent with the local linear convergence of the fixed-horizon method.
For \(N=N_k\to\infty\), the uniform local matrix-power bounds established in Section~\ref{sec:convergence} imply that the forcing ratio tends to zero.
A vanishing relative residual is the direction-accuracy condition used in the local superlinear theory of inexact Newton methods \cite{dembo1982inexact}.
Here the finite-sum predictor is derived from the local costate equations; the Newton residual is used to explain how the horizon controls the accuracy of the resulting direction.
Section~\ref{sec:convergence} establishes convergence of the damped outer update while accounting for the changing local model and the damping factors.}

\blue{The preceding residual analysis uses the exact shifted inverse in Algorithms~\ref{alg:fixed} and~\ref{alg:growing}. For Algorithm~\ref{alg:secant}, the relevant comparison is with standard inverse BFGS, since the shifted inverse is learned from secant data.}
Algorithm~\ref{alg:secant} uses the inverse-BFGS formula \eqref{eq:regularized-bfgs}, but approximates \((M+H_k)^{-1}\) instead of \(H_k^{-1}\), the target of standard inverse BFGS \cite{nocedal2006numerical}.
The regularized pair \((s_k,t_k)\) is consistent with this shifted target: locally \(t_k=(M+H_k)s_k+O(\norm{s_k}^2)\), and the update satisfies \(P_{k+1}t_k=s_k\).
%
The vector \(t_k\) is also the gradient difference of the regularized function \(f(x)+\tfrac12x^\top Mx\), which connects the update to modified-secant BFGS constructions \cite{li2001modified}.
Algorithm~\ref{alg:secant} nevertheless continues to minimize \(f\): the shift is used to learn the internal inverse, and the search direction is formed from the original gradient through the horizon polynomial \eqref{eq:secant-direction}.
The distinction from standard inverse BFGS therefore concerns the shifted matrix target and, for positive horizons, the polynomial correction applied to the preconditioned gradient.
}

\section{Convergence Analysis}\label{sec:convergence}

This section proves the local convergence of the three algorithms. We first establish the stability of the regularized costate factor and analyze the exact fixed- and growing-horizon predictors. For the secant realization, we establish horizon-uniform estimates, prove directional consistency of the regularized update, and derive the local superlinear convergence for its growing-horizon configuration. Define
\[
        A(x):=(M+H(x))^{-1}M.
\]
Let \(H_\star=H(x^\star)\), \(B_\star=(M+H_\star)^{-1}\), and \(A_\star=B_\star M\).

\begin{lemma}[Schur stability of the local costate factor]
\label{lem:A-schur}
Under Assumption~\ref{ass:main}, all eigenvalues of \(A_\star\) are real and belong to \((0,1)\). In particular, \(A_\star\) is Schur stable\blue{, that is, \(\rho(A_\star)<1\)}.
\end{lemma}

\begin{proof}
	Since \(M\succ0\) and \(H_\star\succ0\), the matrix
	\(M+H_\star\) is positive definite. Let
	\[
	S:=(M+H_\star)^{1/2}
	\]
	and define
	\[
	C:=S^{-1}MS^{-1}.
	\]
	Then, \(C\) is symmetric. Moreover,
	\[
	A_\star
	=
	(M+H_\star)^{-1}M
	=
	S^{-2}M
	=
	S^{-1}CS .
	\]
	Hence, \(A_\star\) is similar to the symmetric matrix \(C\), and therefore
	has the same real eigenvalues as \(C\).
	
	It remains to locate the spectrum of \(C\). Since
	\[
	I
	=
	S^{-1}(M+H_\star)S^{-1},
	\]
	we have
	\[
	I-C
	=
	S^{-1}H_\star S^{-1}
	\succ 0 .
	\]
	Together with
	\[
	C=S^{-1}MS^{-1}\succ0,
	\]
	this yields
	\[
	0\prec C\prec I .
	\]
	By the Rayleigh-Ritz characterization for symmetric matrices, every
	eigenvalue of \(C\) belongs to \((0,1)\). Since \(A_\star\) is similar to
	\(C\), the same conclusion holds for \(A_\star\). Thus \(A_\star\) is Schur
	stable.
\end{proof}

We now translate the fixed-horizon algebraic predictor into a local update map. For a fixed horizon \(N\), define
\[
        \Delta_N(x)=\sum_{r=0}^{N}A(x)^rB(x)g(x),
        \quad
        B(x)=(M+H(x))^{-1}.
\]
Algorithm~\ref{alg:fixed} can be written as \(x_{k+1}=x_k-\gamma\Delta_N(x_k)\). Its local behavior is therefore determined by the derivative of \(\Delta_N\) at \(x^\star\). The next lemma computes this derivative and isolates the remaining tail \(A_\star^{N+1}\).

\begin{lemma}[Derivative of the fixed-horizon costate direction]
\label{lem:derivative}
Under Assumption~\ref{ass:main}, for every fixed \(N\ge0\), \(\Delta_N(x^\star)=0\) and
\begin{equation}
        D\Delta_N(x^\star)=I-A_\star^{N+1},
        \label{eq:derivative-DN}
\end{equation}
\blue{where \(D\Delta_N(x^\star)\) denotes the Jacobian matrix of \(\Delta_N\) at \(x^\star\).}
\end{lemma}

\begin{proof}
Since \(g(x^\star)=0\), each summand in \(\Delta_N(x^\star)\) is zero, and hence \(\Delta_N(x^\star)=0\). For \(r=0,\ldots,N\), set
\[
        K_r(x):=A(x)^rB(x).
\]
The continuity of \(H(x)\), together with \(M+H(x)\succ0\), implies that \(A\), \(B\), and \(K_r\) are continuous at \(x^\star\). Thus, for \(e\to0\),
\[
        K_r(x^\star+e)=A_\star^rB_\star+o(1).
\]
Since \(g\) is differentiable at \(x^\star\),
\[
        g(x^\star+e)=H_\star e+o(\norm{e}).
\]
Consequently,
\[
\begin{aligned}
        K_r(x^\star+e)g(x^\star+e)
        &=A_\star^rB_\star H_\star e+o(\norm{e}),
\end{aligned}
\]
which establishes the differentiability of each summand at \(x^\star\). Therefore,
\[
        D\Delta_N(x^\star)
        =
        \sum_{r=0}^{N}A_\star^rB_\star H_\star.
\]
\blue{Using \(B_\star H_\star=I-A_\star\), we obtain}
\[
        D\Delta_N(x^\star)
        =
        \sum_{r=0}^{N}A_\star^r(I-A_\star)
        =
        I-A_\star^{N+1}.
\]
This completes the proof.
\end{proof}

\begin{theorem}[Local convergence of the fixed-horizon algebraic predictor]
	\label{thm:fixed}
	Suppose Assumption~\ref{ass:main} holds and fix \(N\ge0\). Then, there
	exists a neighborhood \(\mathcal U_N\) of \(x^\star\), independent of
	\(\gamma\in(0,1]\), such that, for every \(\gamma\in(0,1]\) and starting from  \(x_0\in\mathcal U_N\), the sequence
	generated by Algorithm~\ref{alg:fixed}
	converges to \(x^\star\). \blue{Moreover, the Jacobian of the update map \(x\mapsto x-\gamma\Delta_N(x)\) at \(x^\star\) is}
	\begin{equation}
		L_{\gamma,N}
		=
		(1-\gamma)I+\gamma A_\star^{N+1}.
		\label{eq:linear-fixed}
	\end{equation}
	For the undamped case \(\gamma=1\), the sharper expansion
	\begin{equation}
		x_{k+1}-x^\star
		=
		A_\star^{N+1}(x_k-x^\star)
		+O(\norm{x_k-x^\star}^2)
		\label{eq:fixed-local-rate}
	\end{equation}
	holds.
\end{theorem}
\begin{proof}
	Let
	\[
	T_{\gamma,N}(x):=x-\gamma\Delta_N(x)
	\]
	be the fixed-horizon update map. Since
	\(\Delta_N(x^\star)=0\) by Lemma~\ref{lem:derivative}, \(x^\star\) is a
	fixed point of \(T_{\gamma,N}\). Moreover,
	\[
	DT_{\gamma,N}(x^\star)
	=
	I-\gamma D\Delta_N(x^\star)
	=
	I-\gamma(I-A_\star^{N+1}),
	\]
	which gives \eqref{eq:linear-fixed}.
	
	\blue{It remains to show that the linear map \(L_{\gamma,N}\) is a contraction map in a suitable weighted norm.} Let
	\(S=(M+H_\star)^{1/2}\) and
	\[
	C:=S^{-1}MS^{-1}.
	\]
	As shown in Lemma~\ref{lem:A-schur},
	\[
	A_\star=S^{-1}CS,
	\quad
	0\prec C\prec I .
	\]
	Hence,
	\[
	L_{\gamma,N}
	=
	S^{-1}\bigl((1-\gamma)I+\gamma C^{N+1}\bigr)S .
	\]
	Define the weighted norm
	\(
	\norm{z}_S:=\norm{Sz}_2 .
	\)
	Since \(C\) is symmetric and \(0\prec C\prec I\), its eigenvalues belong to
	\((0,1)\). Let
	\[
	\eta_N:=1-\lambda_{\max}(C)^{N+1}>0 .
	\]
	Then, for every \(\gamma\in(0,1]\),
	\[
	\begin{aligned}
		\norm{L_{\gamma,N}z}_S
		&=
		\norm{\bigl((1-\gamma)I+\gamma C^{N+1}\bigr)Sz}_2  \\
		&\le
		\bigl(1-\gamma\eta_N\bigr)\norm{z}_S .
	\end{aligned}
	\]
	\blue{Thus, \(L_{\gamma,N}\) is a contraction in the \(S\)-weighted norm.}
	
The expansion established in the proof of Lemma~\ref{lem:derivative} gives, for \(e=x-x^\star\),
	\[
	\Delta_N(x^\star+e)
	=
	(I-A_\star^{N+1})e+R_N(e),
	\quad
	\frac{\norm{R_N(e)}_S}{\norm{e}_S}\to0,
	\]
	as \(e\to0\). Choose a neighborhood \(\mathcal U_N\) of \(x^\star\) such
	that
	\[
	\norm{R_N(e)}_S
	\le
	\frac{\eta_N}{2}\norm{e}_S,
	\quad
	x^\star+e\in\mathcal U_N .
	\]
	Then, for every \(\gamma\in(0,1]\) and every \(x=x^\star+e\in\mathcal U_N\),
	\[
	\begin{aligned}
		\norm{T_{\gamma,N}(x)-x^\star}_S
		&=
		\norm{L_{\gamma,N}e-\gamma R_N(e)}_S        \\
		&\le
		(1-\gamma\eta_N)\norm{e}_S
		+
		\gamma\norm{R_N(e)}_S                         \\
		&\le
		\left(1-\frac{\gamma\eta_N}{2}\right)\norm{e}_S .
	\end{aligned}
	\]
	Thus, \(T_{\gamma,N}\) \blue{contracts the distance to \(x^\star\) in the \(S\)-weighted norm throughout \(\mathcal U_N\)}. The neighborhood is invariant under the update, and repeated application of the preceding estimate shows that, for every fixed \(\gamma\in(0,1]\), the iterates generated from \(x_0\in\mathcal U_N\) converge to \(x^\star\).
	
	We finally prove the sharper expansion for \(\gamma=1\). Under
	Assumption~\ref{ass:main}, the local Lipschitz continuity of \(H\) gives
	\[
	g(x^\star+e)
	=
	H_\star e+O(\norm{e}^2).
	\]
	Moreover, since \(M+H_\star\succ0\), the matrices \(M+H(x)\) remain
	nonsingular in a neighborhood of \(x^\star\). Hence, the inverse map is
	locally Lipschitz there, and
	\[
	B(x^\star+e)=B_\star+O(\norm{e}),
	\quad
	A(x^\star+e)=A_\star+O(\norm{e}).
	\]
	Because \(N\) is fixed, it follows uniformly for \(r=0,\ldots,N\) that
	\[
	A(x^\star+e)^rB(x^\star+e)
	=
	A_\star^rB_\star+O(\norm{e}).
	\]
	Therefore,
	\[
	\begin{aligned}
		\Delta_N(x^\star+e)
		&=
		\sum_{r=0}^{N}
		A(x^\star+e)^rB(x^\star+e)g(x^\star+e)  \\
		&=
		\sum_{r=0}^{N}A_\star^rB_\star H_\star e
		+
		O(\norm{e}^2).
	\end{aligned}
	\]
	Using
	\(
	B_\star H_\star
	=
	I-A_\star,
	\)
	we obtain the telescoping identity
	\[
	\sum_{r=0}^{N}A_\star^rB_\star H_\star
	=
	\sum_{r=0}^{N}A_\star^r(I-A_\star)
	=
	I-A_\star^{N+1}.
	\]
	Thus,
	\[
	\Delta_N(x^\star+e)
	=
	(I-A_\star^{N+1})e+O(\norm{e}^2).
	\]
	For \(\gamma=1\),
	\[
	\begin{aligned}
		x_{k+1}-x^\star
		&=
		e-\Delta_N(x^\star+e)       \\
		&=
		A_\star^{N+1}e+O(\norm{e}^2),
	\end{aligned}
	\]
	which proves \eqref{eq:fixed-local-rate}.
\end{proof}
\blue{When Algorithm~\ref{alg:fixed} uses \(\gamma=1\), the leading term in the next-iteration error is \(A_\star^{N+1}(x_k-x^\star)\).} A larger fixed horizon reduces this factor but does not remove it. The growing-horizon method uses \(N=k\), so the tail decreases from one iteration to the next. Because both the update map and the adaptive damping factor may vary with \(k\), the analysis requires a Taylor bound that is uniform in \(k\). The next theorem shows that damping factors bounded away from zero preserve local convergence. It also shows that superlinear convergence is retained whenever \(1-\gamma_k\) is of the same order as the gradient norm.

\begin{theorem}[Local convergence of the growing-horizon algebraic predictor]
\label{thm:growing}
Suppose Assumption~\ref{ass:main} holds and the damping factors satisfy
\[
        0<\underline\gamma\le\gamma_k\le1,
        \quad k\ge0,
\]
for some constant \(\underline\gamma\). Then, Algorithm~\ref{alg:growing} is locally convergent. More precisely, there exist constants \(C>0\), \(c>0\), and \(\rho_0\in(0,1)\) such that, for all sufficiently small \(x_0-x^\star\), the iterates satisfy
\begin{equation}
        \begin{aligned}
        \norm{x_{k+1}-x^\star}&\le
        \bigl(1-\gamma_k+\gamma_k c\rho_0^{k+1}\bigr)
        \norm{x_k-x^\star}\\
        &\quad+
        C\norm{x_k-x^\star}^2.
        \end{aligned}
        \label{eq:growing-bound}
\end{equation}
If, in addition, there is a constant \(c_\gamma>0\) such that
\begin{equation}
        0\le1-\gamma_k\le c_\gamma\norm{g_k},
        \quad k\ge0,
        \label{eq:adaptive-damping-condition}
\end{equation}
then the iterates either reach \(x^\star\) in finitely many iterations or converge superlinearly, in the sense that
\[
        \frac{\norm{x_{k+1}-x^\star}}{\norm{x_k-x^\star}}\to0, \quad k\rightarrow\infty. 
\]
\end{theorem}
\begin{proof}
	Let \(\Delta_k\) denote the fixed-horizon direction with horizon \(N=k\). At iteration \(k\), Algorithm~\ref{alg:growing} applies the damping factor \(\gamma_k\) to this direction.
	We first establish a Taylor expansion of \(\Delta_k\) that is uniform in
	\(k\). Let
	\[
	S:=(M+H_\star)^{1/2},
	\quad
	C_\star:=S^{-1}MS^{-1}.
	\]
	By Lemma~\ref{lem:A-schur}, we have
	\[
	A_\star=S^{-1}C_\star S,
	\quad
	0\prec C_\star\prec I .
	\]
	Let
	\[
	\alpha:=\lambda_{\max}(C_\star)\in(0,1),
	\]
	and introduce the weighted norm
	\[
	\norm{z}_S:=\norm{Sz}_2,
	\quad
	\norm{G}_S:=\sup_{z\ne0}\frac{\norm{Gz}_S}{\norm{z}_S}.
	\]
	Then,
	\[
	\norm{A_\star^r}_S
	=
	\norm{C_\star^r}_2
	\le
	\alpha^r,
	\quad r\ge0.
	\]
	
	\blue{Under Assumption~\ref{ass:main}, \(H\) is locally Lipschitz near \(x^\star\).
	Since \(M+H_\star\succ0\), the matrix \(M+H(x)\) remains nonsingular in a neighborhood of \(x^\star\).} Consequently,
	\(B(x)=(M+H(x))^{-1}\) and \(A(x)=B(x)M\) are locally Lipschitz. Hence,
	shrinking the neighborhood if necessary, there exist constants
	\(\theta\in(\alpha,1)\), \(b>0\), and \(\ell>0\) such that, for
	\(e=x-x^\star\),
	\begin{equation}
		\norm{A(x)}_S\le\theta,\quad
		\norm{B(x)}_S\le b,
		\label{eq:growing-local-AB-bound}
	\end{equation}
	and
	\begin{equation}
		\norm{A(x)-A_\star}_S
		+
		\norm{B(x)-B_\star}_S
		\le
		\ell\norm{e}_S .
		\label{eq:growing-local-AB-lip}
	\end{equation}
	Moreover, the local Lipschitz continuity of \(H\) gives
	\begin{equation}
		g(x^\star+e)
		=
		H_\star e+\eta(e),
		\quad
		\norm{\eta(e)}_S
		\le
		\ell_g\norm{e}_S^2
		\label{eq:growing-gradient-expansion}
	\end{equation}
	for some \(\ell_g>0\).
	
	Define
	\[
	Q_r(x):=A(x)^rB(x),
	\quad
	Q_r^\star:=A_\star^rB_\star .
	\]
	From \eqref{eq:growing-local-AB-bound}, we have
	\begin{equation}
		\sum_{r=0}^{k}\norm{Q_r(x)}_S
		\le
		\frac{b}{1-\theta},
		\quad k\ge0 .
		\label{eq:growing-Q-bound}
	\end{equation}
	We also need a uniform first-order bound for the coefficient variation.
	For \(r\ge1\), it holds
	\[
	\begin{aligned}
		Q_r(x)-Q_r^\star
		&=
		A(x)^r\bigl(B(x)-B_\star\bigr)\\
		&\quad+
		\sum_{j=0}^{r-1}
		A(x)^j\bigl(A(x)-A_\star\bigr)
		A_\star^{r-1-j}B_\star .
	\end{aligned}
	\]
	Using \eqref{eq:growing-local-AB-bound}-\eqref{eq:growing-local-AB-lip},
	together with \(\norm{A_\star^r}_S\le\alpha^r\) and
	\(\alpha<\theta<1\), we obtain
	\begin{equation}
		\sum_{r=0}^{k}
		\norm{Q_r(x)-Q_r^\star}_S
		\le
		c_Q\norm{e}_S,
		\quad k\ge0 ,
		\label{eq:growing-Q-variation}
	\end{equation}
	for some constant \(c_Q>0\) independent of \(k\).
	
	We now expand \(\Delta_k\). By its definition,
	\[
	\Delta_k(x)
	=
	\sum_{r=0}^{k} Q_r(x)g(x).
	\]
	Using \eqref{eq:growing-gradient-expansion}, we have
	\[
	\begin{aligned}
		&\Delta_k(x^\star+e)
		-
		\sum_{r=0}^{k}Q_r^\star H_\star e\\
		&\quad=\sum_{r=0}^{k}Q_r(x^\star+e)\eta(e)\\
		&\quad+
		\sum_{r=0}^{k}
		\bigl(Q_r(x^\star+e)-Q_r^\star\bigr)H_\star e .
	\end{aligned}
	\]
	By \eqref{eq:growing-Q-bound} and \eqref{eq:growing-Q-variation}, there
	exists \(c_R>0\), independent of \(k\), such that
	\begin{equation}
		\norm{
			\Delta_k(x^\star+e)
			-
			\sum_{r=0}^{k}Q_r^\star H_\star e
		}_S
		\le
		c_R\norm{e}_S^2 .
		\label{eq:growing-uniform-remainder-pre}
	\end{equation}
	Since
	\[
	B_\star H_\star
	=
	I-A_\star,
	\]
	\blue{we obtain}
	\[
	\sum_{r=0}^{k}Q_r^\star H_\star
	=
	\sum_{r=0}^{k}A_\star^r(I-A_\star)
	=
	I-A_\star^{k+1}.
	\]
	Therefore,
	\begin{equation}
		\begin{gathered}
		\Delta_k(x^\star+e)=(I-A_\star^{k+1})e+R_k(e),\\
		\norm{R_k(e)}_S
		\le
		c_R\norm{e}_S^2 ,
		\end{gathered}
		\label{eq:growing-uniform-expansion}
	\end{equation}
	where the constant \(c_R\) is independent of \(k\).
	Let \(e_k=x_k-x^\star\). From \eqref{eq:growing-uniform-expansion},
	\[
	\begin{aligned}
		e_{k+1}
		&=
		e_k-\gamma_k\Delta_k(x_k)  \\
		&=
		\bigl((1-\gamma_k)I+\gamma_k A_\star^{k+1}\bigr)e_k
		-
		\gamma_k R_k(e_k).
	\end{aligned}
	\]
	In the \(S\)-weighted norm, it holds
	\[
	\begin{aligned}
		&\norm{
			\bigl((1-\gamma_k)I+\gamma_k A_\star^{k+1}\bigr)e_k
		}_S\\
		&\quad=
		\norm{
			\bigl((1-\gamma_k)I+\gamma_k C_\star^{k+1}\bigr)Se_k
		}_2     \\
		&\quad\le
		\bigl(1-\gamma_k+\gamma_k\alpha^{k+1}\bigr)
		\norm{e_k}_S .
	\end{aligned}
	\]
	Combining this estimate with \eqref{eq:growing-uniform-expansion} gives
	\begin{equation}
		\norm{e_{k+1}}_S
		\le
		\bigl(1-\gamma_k+\gamma_k\alpha^{k+1}\bigr)\norm{e_k}_S
		+
		\gamma_k c_R\norm{e_k}_S^2 .
		\label{eq:growing-S-bound}
	\end{equation}
	Choose \(\delta>0\) sufficiently small such that
	\(
	c_R\delta\le \frac{1-\alpha}{2}
	\)
	and the ball \(\{x:\norm{x-x^\star}_S\le\delta\}\) is contained in the
	neighborhood where the preceding estimates hold. If
	\(\norm{e_k}_S\le\delta\), then \eqref{eq:growing-S-bound} implies
	\[
	\begin{aligned}
		\norm{e_{k+1}}_S
		&\le
		\left(
		1-\gamma_k(1-\alpha^{k+1})
		+
		\gamma_k c_R\delta
		\right)\norm{e_k}_S        \\
		&\le
		\left(
		1-\frac{\underline\gamma(1-\alpha)}{2}
		\right)\norm{e_k}_S .
	\end{aligned}
	\]
	Thus, the local ball is invariant and the error converges to zero
	geometrically in the weighted norm. Hence, Algorithm~\ref{alg:growing} is
	locally convergent.
	
	It remains to express the estimate in the original norm. Since all norms are
	equivalent in finite-dimension space and \(A_\star\) is Schur stable, there exist
	\(c>0\) and \(\rho_0\in(0,1)\) such that
	\[
	\norm{A_\star^{k+1}}
	\le
	c\rho_0^{k+1},
	\quad k\ge0.
	\]
	Moreover, \eqref{eq:growing-uniform-expansion} also implies, after changing
	the constant if necessary, that
	\[
	\norm{R_k(e)}
	\le
	C\norm{e}^2,
	\quad k\ge0.
	\]
	Therefore,
	\[
	\begin{aligned}
		\norm{x_{k+1}-x^\star}
		&\le
		\bigl(1-\gamma_k+\gamma_k c\rho_0^{k+1}\bigr)
		\norm{x_k-x^\star}\\
		&\quad+
		C\norm{x_k-x^\star}^2,
	\end{aligned}
	\]
	which proves \eqref{eq:growing-bound}.
	
	{If \(x_j=x^\star\) for some finite \(j\), then \(g_j=0\) and \(\widehat d_j=0\), so \(x_{j+1}=x^\star\). Repeating this argument shows that all subsequent iterates remain at \(x^\star\). \blue{Otherwise, \(e_k\ne0\) for all \(k\), and \(e_k\to0\) by the convergence argument above.}}
	{\blue{Assumption~\ref{ass:main} gives \(\norm{g_k}\le L\norm{e_k}\).} If \eqref{eq:adaptive-damping-condition} holds, dividing \eqref{eq:growing-bound} by \(\norm{e_k}\) yields}
	\[
	\frac{\norm{x_{k+1}-x^\star}}
	{\norm{x_k-x^\star}}
	\le
	c_\gamma L\norm{e_k}
	+
	c\rho_0^{k+1}
	+
	C\norm{e_k}
	\to0 .
	\]
	{This proves the stated alternative.}
\end{proof}

\begin{remark}
Under the local assumptions of Theorem~\ref{thm:growing}, let \(e_k=x_k-x^\star\). The estimate \eqref{eq:growing-bound} clarifies three aspects of Algorithm~\ref{alg:growing}: \textup{(i)} A fixed \(0<\gamma<1\) leaves the first-order term \((1-\gamma)e_k\), giving a generally linear local rate, whereas \eqref{eq:adaptive-damping-condition} makes the damping error \(O(\norm{e_k}^2)\) and preserves superlinear convergence. \textup{(ii)} The geometric horizon factor in the full-step analyses of Zhang et al. \cite{zhang2024optimalcontrol} and Wang et al. \cite{wang2025superlinear} also quantifies the damped rate: under \eqref{eq:adaptive-damping-condition}, with \(N_k=k\) and no finite termination, \(\norm{e_{k+1}}/\norm{e_k}=O(\rho_0^k)\), where \(0<\rho_0<1\). With the same damping condition, the horizon-uniform estimates further yield local \(Q\)-quadratic convergence if \(N_k\ge k\) satisfies \(\rho_0^{N_k+1}=O(\norm{g_k})\), consistent with the inexact Newton accuracy principle \cite{dembo1982inexact}. \textup{(iii)} All refinements reuse the current gradient and curvature. Once a factorization of \(M+H_k\), or \(B_k\), is available, each vector refinement costs \(O(n^2)\) in dense arithmetic, and all \(N_k+1\) terms cost \(O((N_k+1)n^2)\).
\end{remark}

We now analyze the Hessian-free method, which replaces \((M+H_k)^{-1}\) by \(P_k\). We first verify that the inverse-BFGS update is well defined and keeps \(P_k\) positive definite.
\begin{proposition}[Positive definiteness of the regularized inverse-secant update]
	\label{prop:bfgs-positive}
	Suppose that Assumption~\ref{ass:main} holds, \(P_k\succ0\), and \(s_k\ne0\).
	Then, the inverse-secant update \eqref{eq:regularized-bfgs}, applied to the
	regularized secant pair \((s_k,t_k)\), is well defined, satisfies
	\[
	P_{k+1}t_k=s_k,
	\]
	and preserves the positive definiteness, i.e., \(P_{k+1}\succ0\).
\end{proposition}
\begin{proof}
	By the construction of the regularized secant pair, Assumption~\ref{ass:main}
	and \(M\succ0\) imply the curvature condition
	\(
	s_k^\top t_k>0
	\)
	whenever \(s_k\ne0\). Hence,
	\[
	\rho_k:=\frac{1}{t_k^\top s_k}
	\]
	is well defined and positive.
	
	For notational brevity, set
	\(
	V_k:=I-\rho_k s_k t_k^\top .
	\)
	Then the inverse-secant update can be written as
	\[
	P_{k+1}
	=
	V_kP_kV_k^\top+\rho_k s_ks_k^\top .
	\]
	We first verify the secant equation. Since
	\[
	V_k^\top t_k
	=
	\left(I-\rho_k t_ks_k^\top\right)t_k
	=
	t_k-\rho_k t_k(s_k^\top t_k)
	=
	0,
	\]
	we have
	\[
	P_{k+1}t_k
	=
	V_kP_kV_k^\top t_k
	+
	\rho_k s_k(s_k^\top t_k)
	=
	s_k .
	\]
	
	It remains to prove positive definiteness. For any \(v\ne0\),
	\[
	\begin{aligned}
		v^\top P_{k+1}v
		&=
		(V_k^\top v)^\top P_k(V_k^\top v)
		+
		\rho_k(s_k^\top v)^2 .
	\end{aligned}
	\]
	Both terms are nonnegative because \(P_k\succ0\) and \(\rho_k>0\). Suppose
	that \(v^\top P_{k+1}v=0\). Then necessarily
	\[
	V_k^\top v=0,
	\quad
	s_k^\top v=0 .
	\]
	The second equality gives
	\[
	V_k^\top v
	=
	v-\rho_k t_k(s_k^\top v)
	=
	v .
	\]
	Thus \(V_k^\top v=0\) implies \(v=0\), contradicting \(v\ne0\). Therefore
	\[
	v^\top P_{k+1}v>0
	\quad
	\forall v\ne0,
	\]
	and hence \(P_{k+1}\succ0\). This is precisely the standard
	inverse-BFGS positive-definiteness mechanism applied to the regularized
	secant pair \cite{nocedal2006numerical,dennis1977quasi}.
\end{proof}

{Positive definiteness alone does not establish convergence. The following technical lemmas control the iterates and the secant surrogate uniformly in the horizon and establish directional consistency. These estimates lead to the local superlinear convergence theorem for the growing-horizon realization.}
We analyze Algorithm~\ref{alg:secant} with arbitrary finite horizons \(N_k\ge0\) before imposing a growth condition. Set
\[
 G:=M+H_\star,\qquad P_\star:=G^{-1},\qquad
 F_N(P):=\sum_{j=0}^{N}(PM)^jP.
\]
For vectors and matrices, use \(\norm{v}_G=(v^\top Gv)^{1/2}\) and its induced norm \(\norm{T}_G=\norm{G^{1/2}TG^{-1/2}}\). Define
\[
 e_k:=x_k-x^\star,\quad \varepsilon_k:=\norm{e_k}_G,\quad
 E(P):=G^{1/2}(P-P_\star)G^{1/2},\quad p(P):=\norm{E(P)}_F,
\]
and write \(E_k=E(P_k)\), \(p_k=p(P_k)\). These quantities are used only in the analysis. In particular, the algorithm does not require \(G\) or \(P_\star\).

\begin{lemma}[Uniform local estimates]\label{lem:secant-uniform}
Suppose Assumption~\ref{ass:main} holds and \(M\succ0\) is fixed. There exist \(\bar p\in(0,1/2)\), \(r\in(0,1)\), and \(C_F,C_L>0\) such that, for every symmetric \(P\) satisfying \(p(P)\le\bar p\) and every nonnegative integer \(N\),
\begin{equation}\label{eq:secant-uniform-series}
 P\succ0,\quad \norm{PM}_G\le r,\quad
 \norm{F_N(P)}_G\le C_F,\quad
 \norm{F_N(P)-F_N(P_\star)}_G\le C_Lp(P).
\end{equation}
Moreover, for each \(\underline\gamma\in(0,1]\), there exist \(R,C_x,C_p>0\), independent of \(N\), such that
\begin{equation}\label{eq:secant-map-uniform}
 \norm{x-\gamma F_N(P)g(x)-x^\star}_G
 \le\bigl(q_0+C_x\norm{x-x^\star}_G+C_pp(P)\bigr)\norm{x-x^\star}_G
\end{equation}
for all \(x\in\mathcal B_R:=\{x:\norm{x-x^\star}_G\le R\}\), \(\gamma\in[\underline\gamma,1]\), and \(P,N\) satisfying the preceding conditions, where
\(a:=\norm{G^{-1/2}MG^{-1/2}}\in(0,1)\) and \(q_0:=1-\underline\gamma(1-a)\).
The radius \(R\) may be chosen independently of \(\underline\gamma\).
\end{lemma}
\begin{proof}
Let \(S=G^{-1/2}MG^{-1/2}\). Since \(G-M=H_\star\succ0\), we have \(0\prec S\prec I\). Choose \(r=(1+a)/2\) and then \(\bar p<1/2\) so that \((1+\bar p)a\le r\). The identities
\[
 G^{1/2}PG^{1/2}=I+E(P),\qquad
 G^{1/2}PMG^{-1/2}=(I+E(P))S
\]
give positive definiteness and \(\norm{PM}_G\le r\). Both \(P\) and \(P^{-1}\) are uniformly bounded on this closed proxy set. The bound for \(F_N(P)\) follows from the geometric series. Moreover, \(\norm{P-P_\star}_G\le c_Gp(P)\) and \(\norm{PM-A_\star}_G\le ap(P)\). The identity
\[
 U^j-V^j=\sum_{\ell=0}^{j-1}U^\ell(U-V)V^{j-1-\ell}
\]
therefore yields
\[
 \norm{F_N(P)-F_N(P_\star)}_G
 \le\left(\frac{c_G}{1-r}+\frac{a\norm{P_\star}_G}{(1-r)^2}\right)p(P),
\]
uniformly in \(N\).

Choose a closed ball \(\mathcal B_R=\{x:\norm{x-x^\star}_G\le R\}\) inside the Hessian-Lipschitz neighborhood. In this ball,
\[
 g(x)=H_\star(x-x^\star)+h(x),\qquad
 \norm{h(x)}_G\le C\norm{x-x^\star}_G^2,\qquad
 \norm{g(x)}_G\le C\norm{x-x^\star}_G.
\]
Since \(F_N(P_\star)H_\star=I-A_\star^{N+1}\) and \(G^{1/2}A_\star G^{-1/2}=S\),
\[
 \norm{(1-\gamma)I+\gamma A_\star^{N+1}}_G
 =(1-\gamma)+\gamma a^{N+1}\le q_0.
\]
Expand the update around \(P_\star\), apply the uniform series bounds, and use the preceding Taylor estimate to obtain \eqref{eq:secant-map-uniform}. The radius \(R\) was chosen using only local smoothness, not the damping lower bound.
\end{proof}

\begin{lemma}[One-step secant error bounds]\label{lem:secant-projector}
Let \(\bar p\) and \(\mathcal B_R\) be as in Lemma~\ref{lem:secant-uniform}. For \(s_k\ne0\), define
\[
 u_k:=\frac{G^{1/2}s_k}{\norm{G^{1/2}s_k}},\qquad
 \Pi_k:=I-u_ku_k^\top,\qquad \sigma_k:=\varepsilon_k+\varepsilon_{k+1}.
\]
After possibly decreasing \(R\), there exist \(C_B,C_D>0\), independent of the horizon and the secant pair, such that every update~\eqref{eq:regularized-bfgs} using the pair~\eqref{eq:regularized-secant-pair}, with \(x_k,x_{k+1}\in\mathcal B_R\), \(s_k\ne0\), and a symmetric \(P_k\) satisfying \(p_k\le\bar p\), obeys
\begin{align}
 E_{k+1}&=\Pi_kE_k\Pi_k+\Delta_k,\qquad \norm{\Delta_k}_F\le C_B\sigma_k,\label{eq:secant-projector-perturbation}\\
 p_{k+1}&\le p_k+C_B\sigma_k,\label{eq:secant-proxy-additive}\\
 p_{k+1}^2&\le p_k^2-\norm{E_ku_k}^2+C_D\sigma_k.\label{eq:secant-direction-drop}
\end{align}
\end{lemma}
\begin{proof}
By the fundamental theorem of calculus,
\[
 t_k=R_ks_k,\qquad R_k:=M+\int_0^1H(x_k+\theta s_k)\,d\theta,\qquad
 \norm{R_k-G}\le C\sigma_k.
\]
The segment lies inside the convex ball. Put \(W_k=I+E_k\), \(v_k=G^{-1/2}R_kG^{-1/2}u_k\), and \(b_k=u_k^\top v_k\). Normalizing the inverse-BFGS update gives
\[
 W_{k+1}=\mathcal L_kW_k\mathcal L_k^\top+b_k^{-1}u_ku_k^\top,
 \qquad \mathcal L_k:=I-u_kv_k^\top/b_k.
\]
For \(R_k=G\), this reduces to \(W_{k+1}=I+\Pi_kE_k\Pi_k\). In general, \(\norm{v_k-u_k}\le C\sigma_k\). Reducing \(R\), independently of \(\underline\gamma\), ensures \(b_k\ge1/2\),
\[
 |b_k^{-1}-1|\le2\norm{v_k-u_k},\qquad
 \norm{\mathcal L_k-\Pi_k}_F\le4\norm{v_k-u_k},\qquad
 \norm{\mathcal L_k}\le3.
\]
In particular, the explicit difference is
\[
 \Delta_k=(\mathcal L_k-\Pi_k)W_k\mathcal L_k^\top
 +\Pi_kW_k(\mathcal L_k-\Pi_k)^\top
 +(b_k^{-1}-1)u_ku_k^\top.
\]
Since \(\norm{W_k}\le1+\bar p\), the Frobenius norm of \(\Delta_k\) is bounded by
\(\bigl[16(1+\bar p)+2\bigr]\norm{v_k-u_k}\), proving \eqref{eq:secant-projector-perturbation} and \eqref{eq:secant-proxy-additive}.

The symmetry of \(E_k\) further gives
\[
 \norm{\Pi_kE_k\Pi_k}_F^2
 =p_k^2-2\norm{E_ku_k}^2+(u_k^\top E_ku_k)^2
 \le p_k^2-\norm{E_ku_k}^2.
\]
Together with \(p_k\le\bar p\), \(\norm{\Delta_k}_F\le C_B\sigma_k\), and \(\sigma_k\le2R\), this proves \eqref{eq:secant-direction-drop}, for example with \(C_D=2\bar pC_B+2RC_B^2\).
\end{proof}

\begin{lemma}[Local convergence and boundedness]\label{lem:secant-local}
Suppose Assumption~\ref{ass:main} holds and \(M\succ0\) is fixed. Fix \(\underline\gamma\in(0,1]\). There exist \(\delta_x,\delta_P,K>0\) and \(q\in(0,1)\), independent of the horizon sequence, such that, for any sequence \(\{N_k\}_{k\ge0}\) of finite nonnegative integers and any damping sequence \(\{\gamma_k\}_{k\ge0}\subset[\underline\gamma,1]\), every initial pair \((x_0,P_0)\) with \(P_0=P_0^\top\) satisfying
\begin{equation}\label{eq:secant-local-initialization}
 \varepsilon_0\le\delta_x,\qquad p_0+K\varepsilon_0\le\delta_P,
\end{equation}
generates well-defined iterates of Algorithm~\ref{alg:secant}. The algorithm either terminates at \(x^\star\) in finitely many iterations or generates an infinite sequence with \(x_k\in\mathcal B_R\), \(P_k\succ0\), and
\begin{equation}\label{eq:secant-local-contraction}
 \varepsilon_{k+1}\le q\varepsilon_k,\qquad
 p_k+K\varepsilon_k\le p_0+K\varepsilon_0\le\delta_P
\end{equation}
for all \(k\ge0\). In the latter case, \(\sum_{k=0}^{\infty}\varepsilon_k<\infty\) and \(\sum_{k=0}^{\infty}\sigma_k<\infty\).
\end{lemma}
\begin{proof}
Choose \(q\in(q_0,1)\), \(\delta_x\le R\), and \(\delta_P\le\bar p\) so that \(q_0+C_x\delta_x+C_p\delta_P\le q\). Take \(K\ge C_B(1+q)/(1-q)\). The initial condition implies \(P_0\succ0\). Whenever the current point and proxy lie in these sets, \eqref{eq:secant-map-uniform} first yields \(\varepsilon_{k+1}\le q\varepsilon_k\le\delta_x\). Thus both endpoints are local, and only then do we apply \eqref{eq:secant-proxy-additive} to obtain
\[
 p_{k+1}+K\varepsilon_{k+1}
 \le p_k+\bigl[C_B(1+q)+Kq\bigr]\varepsilon_k
 \le p_k+K\varepsilon_k.
\]
This closes the induction without assuming invariance in advance. For every \(P\succ0\),
\[
 F_N(P)=P^{1/2}\left[\sum_{j=0}^{N}(P^{1/2}MP^{1/2})^j\right]P^{1/2}\succ0.
\]
Consequently, a nonzero gradient gives \(s_k\ne0\), and Proposition~\ref{prop:bfgs-positive} ensures that every update is well defined and positive definite. A zero gradient is handled by the termination test. Finally, \(\varepsilon_k\le q^k\varepsilon_0\) implies
\[
 \sum_{k=0}^{\infty}\sigma_k\le\frac{1+q}{1-q}\varepsilon_0<\infty.
\]
\end{proof}

\begin{lemma}[Directional consistency]\label{lem:secant-directional}
Suppose the assumptions of Lemma~\ref{lem:secant-local} hold and \((x_0,P_0)\) satisfies~\eqref{eq:secant-local-initialization}. If Algorithm~\ref{alg:secant} generates an infinite sequence, then \(s_k\ne0\) for all \(k\ge0\) and, with \(Q_k:=P_k^{-1}\),
\begin{equation}\label{eq:secant-DM}
 \zeta_k:=\frac{\norm{(Q_k-G)s_k}}{\norm{s_k}}\longrightarrow0.
\end{equation}
\end{lemma}
\begin{proof}
Summing \eqref{eq:secant-direction-drop} gives
\[
 \sum_{k=0}^{m}\norm{E_ku_k}^2
 \le p_0^2-p_{m+1}^2+C_D\sum_{k=0}^{m}\sigma_k
 \le p_0^2+C_D\sum_{k=0}^{\infty}\sigma_k<\infty.
\]
Thus \(\norm{E_ku_k}\to0\). The identities
\[
 E_ku_k=\frac{G^{1/2}(P_kG-I)s_k}{\norm{G^{1/2}s_k}},\qquad
 (Q_k-G)s_k=-Q_k(P_kG-I)s_k
\]
and the uniform boundedness of \(Q_k\) imply
\[
 \zeta_k\le\norm{Q_kG^{-1/2}}\norm{G^{1/2}}\norm{E_ku_k}\to0.
\]
This establishes a shifted Dennis--Mor\'e-type condition directly from the regularized inverse-BFGS update, without assuming \(P_k\to P_\star\) \cite{dennis1977quasi}.
\end{proof}

\begin{theorem}[Local superlinear convergence]\label{thm:secant-superlinear}
Suppose the assumptions of Lemma~\ref{lem:secant-local} hold and \((x_0,P_0)\) satisfies~\eqref{eq:secant-local-initialization}. Assume further that
\begin{equation}\label{eq:secant-superlinear-conditions}
 N_k\to\infty,\qquad \gamma_k\to1.
\end{equation}
Then Algorithm~\ref{alg:secant} either terminates at \(x^\star\) in finitely many iterations or generates a sequence converging \(Q\)-superlinearly to \(x^\star\), that is,
\[
 \frac{\norm{x_{k+1}-x^\star}}{\norm{x_k-x^\star}}\to0.
\]
\end{theorem}
\begin{proof}
Consider the infinite-iteration case. For every invertible \(P\), the finite sum satisfies the exact identity
\begin{equation}\label{eq:secant-exact-residual}
 (P^{-1}-M)F_N(P)=(I-MP)\sum_{j=0}^{N}(MP)^j=I-(MP)^{N+1}.
\end{equation}
No commutativity is required. Set \(T_k=(MP_k)^{N_k+1}\). Since
\((MP_k)^j=P_k^{-1}(P_kM)^jP_k\), the uniform bounds imply \(\norm{T_k}\le C r^{N_k+1}\). Also, \(\norm{s_k}\le C\norm{e_k}\) by \eqref{eq:secant-uniform-series} and local gradient Lipschitz continuity. Using \(s_k=-\gamma_kd_k^{\rm sec}\) in \eqref{eq:secant-exact-residual} gives
\[
 H_\star s_k=-\gamma_kg_k+\gamma_kT_kg_k-(Q_k-G)s_k.
\]
Write \(g_k=H_\star e_k+h_k\), where \(\norm{h_k}\le C\norm{e_k}^2\). Then
\[
 H_\star e_{k+1}=(1-\gamma_k)H_\star e_k-\gamma_kh_k
                   +\gamma_kT_kg_k-(Q_k-G)s_k.
\]
Since \(H_\star\succ0\),
\begin{equation}\label{eq:secant-superlinear-ratio}
 \frac{\norm{e_{k+1}}}{\norm{e_k}}
 \le C\left[(1-\gamma_k)+\norm{e_k}+r^{N_k+1}+\zeta_k\right]\to0.
\end{equation}
Here local convergence follows from Lemma~\ref{lem:secant-local}, and \(\zeta_k\to0\) follows from Lemma~\ref{lem:secant-directional}. This proves the claim.
\end{proof}

\begin{remark}
The choice \(N_k=k\) with \eqref{eq:secant-adaptive-damping} satisfies these conditions locally. To see this without a circular neighborhood choice, first fix the outer ball using smoothness and Lemma~\ref{lem:secant-projector}. Then bound \(\norm{g(x)}\) on that ball, obtaining a positive damping lower bound, and finally choose the smaller initialization neighborhood in Lemma~\ref{lem:secant-local}. Its induction keeps the iterates inside the ball, and \(g_k\to0\) gives \(\gamma_k\to1\).
%
For a fixed horizon, Lemma~\ref{lem:secant-local} still gives a local linear convergence guarantee, but superlinear convergence cannot generally be expected. For \(f(x)=x^2/2\), \(M=1\), \(P_0=1/2\), \(N=1\), and \(\gamma=1\), the secant update keeps \(P_k=1/2\) and gives exactly \(x_{k+1}=x_k/4\). Likewise, a fixed \(\gamma<1\) leaves a nonvanishing damping term even if the horizon grows. A finite horizon cap is therefore not covered by Theorem~\ref{thm:secant-superlinear}. The result establishes a local convergence class, not a guarantee of lower total cost than BFGS.
\end{remark}

The preceding analysis also reveals how the finite-horizon costate predictors are connected with classical optimization steps. At the boundary horizon \(N=0\), the exact optimality system of the auxiliary control problem gives
\[
        M(x_k-x_{k+1})=g(x_{k+1}).
\]
This is the implicit metric proximal-point relation for \(f\). Algorithm~\ref{alg:fixed} does not solve this implicit equation. Instead, after locally linearizing the future gradient, its \(N=0\) update becomes the explicit regularized Newton step
\[
        x_{k+1}=x_k-\gamma(M+H_k)^{-1}g_k .
\]
When \(M\) dominates \(H_k\), the update behaves like a preconditioned gradient step. When \(M\to0\) and \(H_k\) is nonsingular, it formally approaches the damped Newton step.
%
For a positive fixed horizon, the direction admits the representation
\[
        d_{k,N}
        =
        (I-A_k^{N+1})H_k^{-1}g_k
\]
and therefore differs from the Newton direction by the tail term \(A_k^{N+1}H_k^{-1}g_k\). Thus, the horizon directly controls how much of this tail remains. For the growing-horizon method, the local stability of \(A_k\) and the increase of \(N_k\) together drive the tail to zero.

Algorithm~\ref{alg:secant} uses the inverse-BFGS formula but learns a shifted inverse from the regularized pair \((s_k,Ms_k+y_k)\). The horizon polynomial then converts this approximation into a direction for the original objective, rather than for a regularized objective. With a fixed horizon, a nonzero truncation tail generally remains; with a growing horizon and \(\gamma_k\to1\), the tail and outer damping deviation vanish. The directional consistency proved above supplies the remaining accuracy needed for local superlinear convergence, without requiring convergence of the whole surrogate matrix. Here, \(M\) determines the curvature shift inside the predictor, whereas \(\gamma_k\) scales the final displacement. At a nonconvex point, a sufficiently large \(M\) can make \(M+H_k\) positive definite even when \(H_k\) is singular or indefinite, consistent with \cite{zhang2024optimalcontrol}. The nonconvex experiment below examines this shifted-curvature effect empirically; it is not covered by the strongly convex convergence theorems.
\section{Numerical Experiments}\label{sec:numerical-experiments}

This section presents three experiments. First, on a strongly convex logistic-regression problem, we compare Algorithms~1--3 with the full-step finite-sum reference and the diagonal-curvature predictor of Wang et al. \cite{wang2025superlinear}, as well as with classical methods. Both fixed- and growing-horizon configurations of Algorithm~3 are included. Second, another strongly convex problem isolates the effect of adaptive damping in Algorithm~2. Finally, we test the predictors at a negative-curvature point outside the scope of our theory, retaining the fixed-horizon configuration of Algorithm~3. The classical baselines are gradient descent, Nesterov acceleration \cite{nesterov1983method,nesterov2004introductory}, Newton and damped Newton, and BFGS.

\subsection{Example 1: Regularized Logistic Regression}

The first experiment uses the \(\ell_2\)-regularized logistic regression objective
\begin{equation}
        \begin{aligned}
        f_{\rm log}(x)&=
        \frac1m\sum_{i=1}^{m}
        \log\!\left(1+\exp(-b_i a_i^\top x)\right)\\
        &\quad+\frac{\lambda}{2}\norm{x}^2,\\
        &\quad d=50,\quad m=300,\quad \lambda=10^{-3},
        \end{aligned}
        \label{eq:logistic-test}
\end{equation}
where \(a_i\in\R^d\) are synthetic Gaussian features and \(b_i\in\{-1,1\}\) are labels from a noisy linear classifier. Logistic regression is a standard smooth convex model \cite{hastie2009elements}, and the \(\ell_2\) term makes it strongly convex. Its Hessian is
\[
        \nabla^2 f_{\rm log}(x)
        =
        \frac1m A^\top W(x)A+\lambda I,
        \quad
        0\preceq W(x)\preceq \frac14 I,
\]
where \(A=[a_1,\ldots,a_m]^\top\in\mathbb R^{m\times d}\) is the data matrix.
Moreover, \(W(x)=\operatorname{diag}(w_1(x),\ldots,w_m(x))\), where
\(w_i(x)=\sigma_i(x)(1-\sigma_i(x))\) and
\(\sigma_i(x)=(1+\exp(b_i a_i^\top x))^{-1}\). So the global curvature constants may be taken as
\[
        L_{\rm log}:=\frac{1}{4m}\norm{A}_2^2+\lambda,
        \quad
        \mu_{\rm log}:=\lambda .
\]
The initial point is \(x_0=(5,-4,\ldots,5,-4)\in\R^{50}\), and it is fixed for all methods. The reference minimizer \(x^\star\) is computed by a high-accuracy damped Newton solve and is used only for reporting \(\norm{x_k-x^\star}\).

We choose the parameters from these curvature bounds. Gradient descent uses \(\eta_{\rm GD}=0.45/L_{\rm log}\), and Nesterov acceleration uses
\[
        \eta_{\rm NAG}=0.9/L_{\rm log},
        \quad
        \beta_{\rm NAG}
        =
        \frac{\sqrt{L_{\rm log}}-\sqrt{\mu_{\rm log}}}
        {\sqrt{L_{\rm log}}+\sqrt{\mu_{\rm log}}},
\]
following \cite{nesterov2004introductory}. The factor \(0.9\) reduces sensitivity to the estimated upper bound.

For the Hessian-based predictors, we set \(M=\alpha I\), with \(\alpha=3\times10^{-4}\). Algorithm~1 uses \(N=3\) and \(\gamma_1=0.99\), whereas Algorithm~2 uses the uncapped horizon \(N_k=k\) and \(\gamma_2=1\). The Wang finite-sum reference uses the same \(M\) and \(N=3\) as Algorithm~1 but takes the full step. For \(N=3\), the local tail bound is
\[
        \left(\frac{\alpha}{\alpha+\mu_{\rm log}}\right)^{N+1}
        \approx
        2.84\times10^{-3},
\]
This value keeps the regularized systems well conditioned while leaving a visible finite-horizon correction. Algorithm~1 uses the same \((M,N)\) as the Wang full-step reference but scales the applied displacement by \(\gamma_1=0.99\). Algorithm~2 instead lets the horizon grow and uses \(\gamma_2=1\), which preserves the superlinear mechanism identified in Section~\ref{sec:convergence}.
%
We compare two configurations of Algorithm~3, using the same \(M_{\rm sec}=3\times10^{-6}I\) and the same inverse-surrogate initialization. The fixed-horizon configuration retains \(N=1\) and \(\gamma_k=0.86\). The growing-horizon configuration uses \(N_k=k\) without a finite cap and \(\gamma_k=(1+10\norm{g_k}/\sqrt d)^{-1}\). This schedule ensures \(N_k\to\infty\). The damping factor has a positive lower bound on a fixed local neighborhood and approaches \(1\) when \(\norm{g_k}\to0\).

\begin{figure}[t]
	\color{black}
	\centering
	\includegraphics[width=0.75\linewidth]{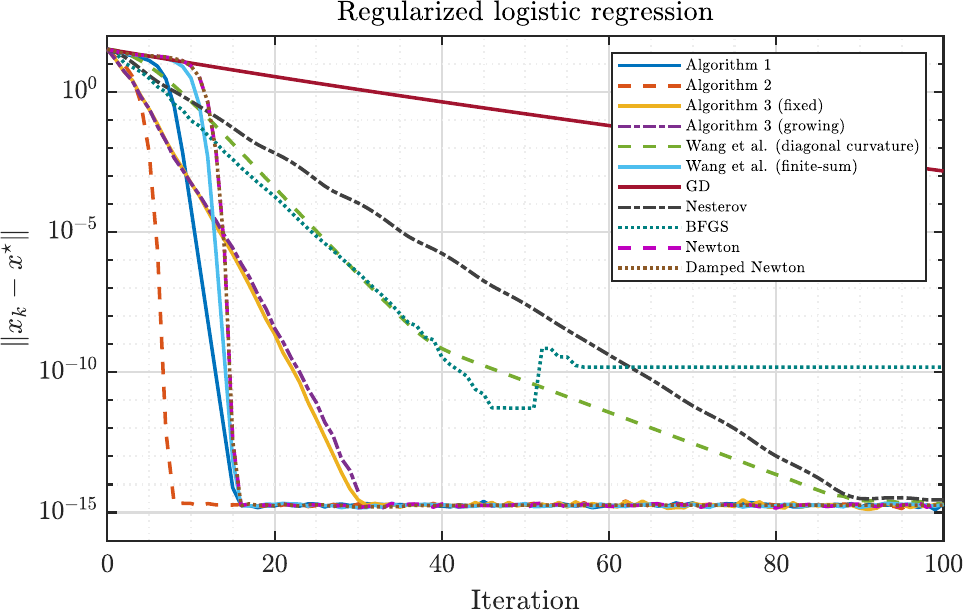}
	\caption{{Regularized logistic regression benchmark with fixed- and growing-horizon configurations of Algorithm~3.}}
	\label{fig:logistic}
\end{figure}
\begin{table}[t]
\centering
\caption{{Regularized logistic regression benchmark.}}
\label{tab:logistic-summary}
\setlength{\tabcolsep}{2.7pt}
\begin{tabular}{lccccc}
\hline
Method & CPU time (s) & Final error\textsuperscript{*} & Iter.\textsuperscript{*} & Grad. eval. & Full Hess. eval.\\
\hline
\multicolumn{6}{l}{\emph{First-order, Hessian-free, or reduced-curvature methods, tolerance $10^{-8}$}}\\
Algorithm 3 (fixed) & $1.27\times10^{-3}$ & $7.59\times10^{-9}$ & 19 & 20 & 0\\
Algorithm 3 (growing) & $1.71\times10^{-3}$ & $3.73\times10^{-9}$ & 20 & 21 & 0\\
Wang et al.~\cite{wang2025superlinear} (diagonal curvature) & $3.75\times10^{-3}$ & $9.90\times10^{-9}$ & 35 & 35 & 0\\
BFGS & $6.04\times10^{-3}$ & $5.97\times10^{-9}$ & 36 & 37 & 0\\
Nesterov & $2.20\times10^{-3}$ & $7.46\times10^{-9}$ & 53 & 53 & 0\\
GD & $9.60\times10^{-3}$ & $9.91\times10^{-9}$ & 234 & 234 & 0\\
\hline
\multicolumn{6}{l}{\emph{Second-order or Hessian-based methods, tolerance $10^{-14}$}}\\
Algorithm 2 & $1.64\times10^{-3}$ & $1.99\times10^{-15}$ & 8 & 8 & 8\\
Algorithm 1 & $3.19\times10^{-3}$ & $7.65\times10^{-15}$ & 15 & 15 & 15\\
Newton & $3.01\times10^{-3}$ & $1.75\times10^{-15}$ & 16 & 16 & 16\\
Wang et al.~\cite{wang2025superlinear} (finite-sum) & $3.39\times10^{-3}$ & $1.74\times10^{-15}$ & 16 & 16 & 16\\
Damped Newton & $4.59\times10^{-3}$ & $1.75\times10^{-15}$ & 16 & 16 & 16\\
\hline
\end{tabular}
\par\smallskip
\begin{minipage}{\linewidth}
\footnotesize
\textsuperscript{*} Iter. reports the number of iterations needed to satisfy $\norm{x_k-x^\star}\le10^{-8}$ (first group) or $\norm{x_k-x^\star}\le10^{-14}$ (second group) for the first time. Final error is the error norm at that iteration.
\end{minipage}
\end{table}

We initialize \(P_0\) from the regularized curvature bounds:
\[
        M_{\rm sec}+\mu_{\rm log}I
        \preceq
        M_{\rm sec}+\nabla^2 f(x)
        \preceq
        M_{\rm sec}+L_{\rm log}I .
\]
A conservative choice is \((M_{\rm sec}+L_{\rm log}I)^{-1}\). Instead, we use the geometric center of the curvature interval:
\[
        \begin{gathered}
        \ell_0
        =
        \sqrt{(\alpha_{\rm sec}+\mu_{\rm log})(\alpha_{\rm sec}+L_{\rm log})}
        -\alpha_{\rm sec},\\
        P_0=(M_{\rm sec}+\ell_0 I)^{-1}.
        \end{gathered}
\]
Thus \(\alpha_{\rm sec}+\ell_0\) is the geometric mean of the lower and upper eigenvalue bounds. This gives \(P_0\) the right spectral scale without the very small initial steps of the conservative choice. The upper bound still gives
\[
        (M_{\rm sec}+L_{\rm log}I)^{-1}
        \preceq
        (M_{\rm sec}+\nabla^2 f(x))^{-1}.
\]
Hence the initialization follows from known curvature constants rather than an arbitrary scale.

	The diagonal-curvature predictor of Wang et al. replaces \(H_k\) by \(\Lambda_k=\diag(H_k)\) \cite{wang2025superlinear}. It uses the full outer step, a growing horizon capped at 30, and the diagonal matrix \(D_{\rm diag}=0.4L_{\rm log}^{-1}I\). This value gives the fewest iterations among the successful values in the calibration grid used by the experiment script. No parameter of Algorithm~3 is retuned after adding this baseline. 
Newton uses \(x_{k+1}=x_k-H_k^{-1}g_k\). Damped Newton applies Armijo backtracking to a descent Newton direction and otherwise uses the gradient direction. Classical BFGS uses the same line search and starts from \(P_0=L_{\rm log}^{-1}I\) \cite{nocedal2006numerical}.

Figure~\ref{fig:logistic} and Table~\ref{tab:logistic-summary} show the results. The first-order, Hessian-free, and reduced-curvature methods use tolerance \(10^{-8}\); the Hessian-based methods use \(10^{-14}\). 
%
With the same \((M,N)\), Algorithm~1 reaches the second-order tolerance in 15 iterations, compared with 16 for the Wang full-step reference. Algorithm~2 requires 8 iterations. In the first-order, Hessian-free, and reduced-curvature group, the fixed and growing configurations of Algorithm~3 require 19 and 20 iterations, respectively, compared with 35 for the Wang diagonal predictor and 36 for BFGS. Their average CPU times are approximately \(1.27\) and \(1.71\) ms, compared with \(3.75\) ms and \(6.04\) ms for the latter two methods. 

\subsection{Example 2: Adaptive Damping on a Strongly Convex Problem}

The second experiment isolates the effect of damping in the growing-horizon predictor. We consider the separable log-cosh objective
\begin{equation}
        \begin{gathered}
        f_{\rm ad}(x)
        =
        \sum_{j=1}^{d}\log\!\bigl(\cosh(x_j)\bigr)
        +\frac{\mu}{2}\norm{x}^{2},\\
        d=50,\quad \mu=0.35 .
        \end{gathered}
        \label{eq:adaptive-damping-test}
\end{equation}
Its gradient and Hessian are
\[
        g(x)=\bigl[\tanh(x_j)+\mu x_j\bigr]_{j=1}^{d},
        \quad
        H(x)=\diag\!\bigl(\operatorname{sech}^{2}(x_j)+\mu\bigr).
\]
Hence \(x^\star=0\) is the unique minimizer and
\(
        \mu I\preceq H(x)\preceq(1+\mu)I .
\) 
The derivative of each diagonal Hessian entry is bounded, so the Hessian is globally Lipschitz. Thus, this objective satisfies the strongly convex assumptions used in the local analysis.

Both runs use \(M=0.04I\), the growing horizon \(N_k=k\), and the deterministic initial point
\[
        x_{0,j}
        =
        0.5+\frac{5.5(j-1)}{d-1},
        \quad j=1,\ldots,d,
\]
whose coordinates are equally spaced from \(0.5\) to \(6\). The full-step realization sets \(\gamma_k=1\). For comparison, we use the adaptive damping factor
\begin{equation}
        \gamma_k
        =
        \frac{1}{1+1.4\norm{g_k}/\sqrt d}.
        \label{eq:adaptive-damping-rule}
\end{equation}
Here \(\norm{g_k}/\sqrt d\) is the root-mean-square gradient magnitude. This damping factor shortens the update when this magnitude is large and approaches the full step as the gradient vanishes. {Only the outer damping differs between the two runs; the growing-horizon direction formula, initial point, control weight, and horizon schedule are identical.} Moreover,
\[
        0\le1-\gamma_k
        \le
        \frac{1.4}{\sqrt d}\norm{g_k},
\]
so the adaptive damping factor satisfies \eqref{eq:adaptive-damping-condition}. Theorem~\ref{thm:growing} therefore applies whenever the initial iterate lies in the local neighborhood specified there.

\begin{figure*}[t]
    \color{black}
    \centering
    \includegraphics[width=0.9\linewidth]{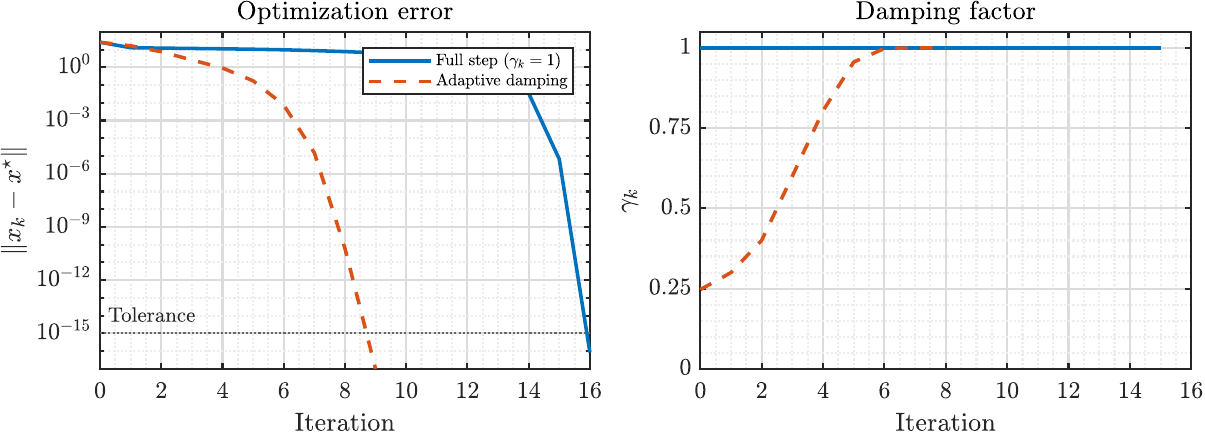}
    \caption{Growing-horizon comparison on the strongly convex log-cosh problem \eqref{eq:adaptive-damping-test}: optimization error (left) and damping factor \(\gamma_k\) (right).}
    \label{fig:adaptive-damping}
\end{figure*}

\begin{table}[H]
\centering
\caption{Full-step and adaptive-damping comparison.}
\label{tab:adaptive-damping-summary}
\setlength{\tabcolsep}{4.5pt}
\begin{tabular}{lccccc}
\hline
Method & CPU time (s) & Final error\textsuperscript{*} & Iter.\textsuperscript{*} & Initial $\gamma_k$ & Final $\gamma_k$\\
\hline
Full step ($\gamma_k=1$) & $9.69\times10^{-5}$ & $8.46\times10^{-17}$ & 16 & 1.000 & 1.000\\
Adaptive damping & $5.26\times10^{-5}$ & $1.01\times10^{-21}$ & 9 & 0.247 & 1.000\\
\hline
\end{tabular}
\par\smallskip
\begin{minipage}{\linewidth}
\footnotesize
\textsuperscript{*} Iter. reports the number of iterations needed to satisfy $\norm{x_k-x^\star}\le10^{-15}$ for the first time. Final error is the error norm at that iteration.
\end{minipage}
\end{table}

CPU time is the per-run average over 30 batches of 200 runs after three untimed warm-ups. Figure~\ref{fig:adaptive-damping} and Table~\ref{tab:adaptive-damping-summary} show that both realizations converge from the same initial point. The full-step method reaches the tolerance \(10^{-15}\) in 16 iterations. The adaptive damping factor starts from \(\gamma_0=0.247\), increases to one as the gradient decreases, and reaches the same tolerance in 9 iterations. In this test, adaptive damping therefore shortens the transient phase and becomes negligible near the minimizer.

\subsection{Example 3: Coupled Double-Well Problem}

The third experiment uses the coupled double-well objective
\begin{equation}
        \begin{gathered}
        f_{\rm dw}(x)
        =
        \sum_{i=1}^{d}\frac14(x_i^2-1)^2
        +
        \frac{\beta}{2}
        \sum_{i=1}^{d-1}(x_{i+1}-x_i)^2,\\
        d=20,\quad \beta=0.03 .
        \end{gathered}
        \label{eq:doublewell-test}
\end{equation}
This objective is nonconvex and has two constant global minimizers, \(x=\pm\mathbf 1\). We start from a small positive point in a negative-curvature region and measure error from \(x^\star=\mathbf 1\). Let \(L_{\rm c}\) be the one-dimensional chain Laplacian. Then
\[
        \nabla^2 f_{\rm dw}(x)
        =
        \diag(3x_i^2-1)+\beta L_{\rm c}.
\]
We take
\[
        x_0=10^{-3}\mathbf 1,
        \quad
        x^\star=\mathbf 1 .
\]
Since \(L_{\rm c}\mathbf 1=0\) and \(\lambda_{\max}(L_{\rm c})<4\),
\[
        \nabla^2 f_{\rm dw}(x_0)
        =
        (-1+3\cdot10^{-6})I+\beta L_{\rm c}
        \prec0.
\]
In particular, the raw Hessian is negative definite at the initial point. Algorithms~2 and 3 use \(M=1.1I\), whereas Algorithm~1 and the Wang reference use \(M=2I\). Both choices make the shifted curvature positive definite:
\[
\begin{aligned}
        1.1I+\nabla^2 f_{\rm dw}(x_0)
        &=(0.100003)I+0.03L_{\rm c}\succ0,\\
        2I+\nabla^2 f_{\rm dw}(x_0)
        &=(1.000003)I+0.03L_{\rm c}\succ0.
\end{aligned}
\]
Because \(x_0\) is constant, \(L_{\rm c}x_0=0\). We can therefore understand the first step through the scalar model \(\phi(t)=\frac14(t^2-1)^2\). At \(t_0=10^{-3}\),
\[
        \phi'(t_0)=t_0(t_0^2-1)<0,
        \quad
        \phi''(t_0)=3t_0^2-1<0 .
\]
The raw Newton update is
\[
        t_0-\frac{\phi'(t_0)}{\phi''(t_0)}
        =
        t_0-\frac{t_0(t_0^2-1)}{3t_0^2-1}
        \approx
        -2t_0^3,
\]
which moves back toward the strict local maximizer at the origin instead of toward \(+1\). The shifted scalar curvatures are \(1.1+\phi''(t_0)\approx0.100003>0\) for Algorithms~2 and 3 and \(2+\phi''(t_0)\approx1.000003>0\) for Algorithm~1 and the Wang reference. Their first directions therefore have the opposite sign to the raw Newton direction and move toward the positive well. The finite-horizon sums build on these regularized directions while keeping the linear systems well defined. This experiment does not establish a nonconvex convergence result; it only tests the effect of the curvature shift at a negative-curvature point.

This nonconvex problem has no global pair \((\mu,L)\). We use \(L_{\rm dw}=4+4\beta\) only as a reference scale and set \(\eta_{\rm GD}=0.45/L_{\rm dw}\). The Nesterov-style baseline uses the same step and momentum \(0.5\). Algorithm~1 and the Wang reference use \(M=2I\) and \(N=4\), with damping \(0.995\) and \(1\), respectively. Algorithm~2 uses \(M=1.1I\), \(N_k=k\), and \(\gamma_k=1\). Here Algorithm~3 retains its fixed-horizon configuration, with \(M_{\rm sec}=1.1I\), \(N=2\), \(\gamma_k=0.8\), and \(P_0=0.05(M_{\rm sec}+2I)^{-1}\). BFGS uses Armijo line search and \(P_0=L_{\rm dw}^{-1}I\). 
\begin{figure}[t]
    \color{black}
    \centering
    \includegraphics[width=0.75\linewidth]{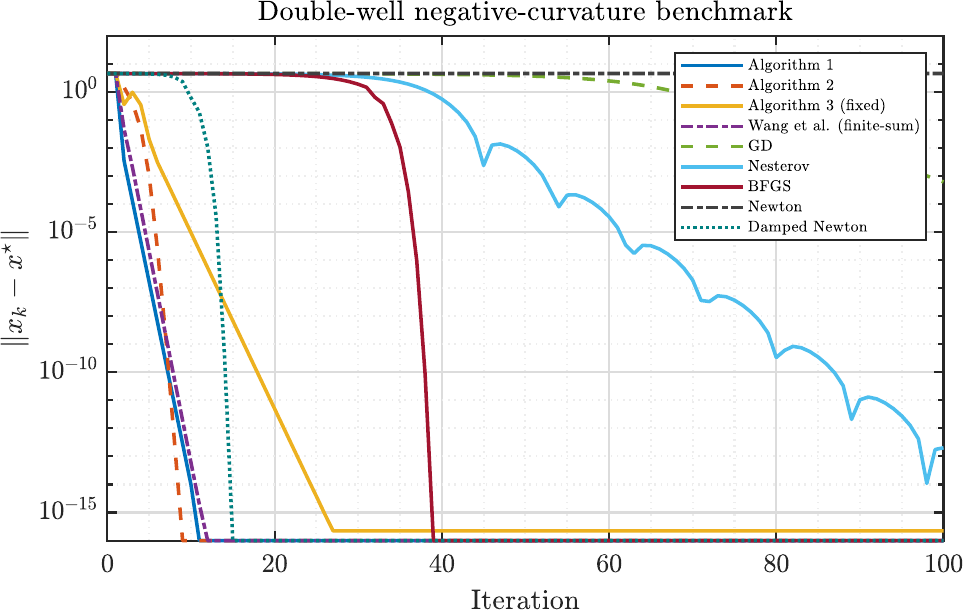}
    \caption{{Double-well benchmark from a negative-curvature initial point, using the fixed-horizon configuration of Algorithm~3.}}
    \label{fig:doublewell}
\end{figure}

\begin{table}[H]
\centering
\caption{{Negative-curvature double-well benchmark.}}
\label{tab:doublewell-summary}
\begin{tabular}{lccccc}
\hline
Method & CPU time (s) & Final error\textsuperscript{*} & Iter.\textsuperscript{*} & Grad. eval. & Hess. eval.\\
\hline
\multicolumn{6}{l}{\emph{First-order or Hessian-free methods, tolerance $10^{-8}$}}\\
Algorithm 3 (fixed) & $1.45\times10^{-4}$ & $6.92\times10^{-9}$ & 15 & 16 & 0\\
BFGS & $9.11\times10^{-4}$ & $8.83\times10^{-11}$ & 38 & 39 & 0\\
Nesterov & $1.09\times10^{-3}$ & $6.80\times10^{-9}$ & 78 & 78 & 0\\
GD & $1.95\times10^{-3}$ & $9.32\times10^{-9}$ & 145 & 145 & 0\\
\hline
\multicolumn{6}{l}{\emph{Second-order or Hessian-based methods, tolerance $10^{-14}$}}\\
Algorithm 2 & $5.30\times10^{-4}$ & $<10^{-16}$ & 9 & 9 & 9\\
Algorithm 1 & $6.61\times10^{-4}$ & $9.93\times10^{-15}$ & 10 & 10 & 10\\
Wang et al.~\cite{wang2025superlinear} (finite-sum) & $6.20\times10^{-4}$ & $1.99\times10^{-15}$ & 11 & 11 & 11\\
Damped Newton & $7.63\times10^{-4}$ & $<10^{-16}$ & 15 & 15 & 15\\
Newton & $4.43\times10^{-3}$ & $4.47\times10^{0}$ & -- & -- & --\\
\hline
\end{tabular}
\par\smallskip
\begin{minipage}{\linewidth}
\footnotesize
\textsuperscript{*} Iter. reports the number of iterations needed to satisfy $\norm{x_k-x^\star}\le10^{-8}$ (first group) or $\norm{x_k-x^\star}\le10^{-14}$ (second group) for the first time. Final error is the error norm at that iteration. If the tolerance is not reached, Iter. is shown as a dash and Final error is the error norm at termination.
\end{minipage}
\end{table}

Figure~\ref{fig:doublewell} and Table~\ref{tab:doublewell-summary} show the effect of the curvature shifts. Raw Newton moves toward the strict local maximizer at the origin, whereas damped Newton and BFGS avoid this behavior through line search and curvature safeguards. Algorithms~1--3 and the Wang reference remain well defined from the first step using shifted curvature information. The fixed-horizon Algorithm~3 requires 15 iterations and 16 gradient evaluations, with an average CPU time of \(0.145\) ms, the lowest in its comparison group. In the Hessian-based group, Algorithm~2 requires 9 iterations and Algorithm~1 requires 10.
 The results support the interpretation of \(M\) as curvature regularization and suggest that the predictor may remain useful beyond the strongly convex setting.
\section{Conclusion}\label{sec:conclusion}

Building on the control construction of Zhang et al. and the algebraic predictors of Wang et al., this paper developed a damped Hessian-free secant realization that learns the shifted inverse from regularized gradient differences. The learned matrix enters a horizon polynomial, so no Hessian evaluations or shifted linear solves are required. The analysis distinguishes fixed-horizon truncation, outer damping, and surrogate accuracy. Under suitable local initialization, horizon-uniform estimates ensure convergence of the secant realization, and the regularized inverse-BFGS update yields directional consistency without requiring convergence of the entire surrogate. Consequently, a horizon growing without bound and damping factors approaching one give local superlinear convergence; a fixed horizon retains a local linear guarantee. The experiments compare both secant configurations with classical and reduced-curvature methods, show the transient effect of adaptive damping, and examine curvature shifting outside the strongly convex theory.

\bibliographystyle{IEEEtran}
\bibliography{references}

\end{document}